\documentclass[12pt]{amsart}
\pdfoutput=1
\usepackage[margin=1in]{geometry}
\usepackage[utf8]{inputenc}
\usepackage{graphicx,cite}
\usepackage[
  colorlinks=true,
  linkcolor=blue!60!black,
  citecolor=blue!60!black,
  urlcolor=blue!60!black
]{hyperref}
\usepackage{amsmath,amssymb}
\usepackage{amsthm}
\usepackage{color}
\usepackage{tikz}
\usepackage{pgfplots}
\pgfplotsset{compat=1.18}
\usepgfplotslibrary{fillbetween}
\allowdisplaybreaks

\makeatletter
\def\l@section{\@tocline{1}{12pt plus2pt}{0pt}{}{\bfseries}}
\def\l@subsection{\@tocline{2}{0pt}{2pc}{2pc}{}}
\makeatother

\makeatletter
\def\subsection{\@startsection{subsection}{2}{\z@}%
  {-3.25ex\@plus -1ex \@minus -.2ex}%
  {1.5ex \@plus .2ex}%
  {\normalfont\bfseries\boldmath}}
\def\subsubsection{\@startsection{subsubsection}{3}%
  \z@{.5\linespacing\@plus.7\linespacing}{-.5em}%
  {\normalfont\bfseries\boldmath}}
\renewcommand\paragraph{\@startsection{paragraph}{4}{\z@}%
  {3.25ex \@plus1ex \@minus.2ex}%
  {-1em}%
  {\normalfont\normalsize\bfseries}}
\makeatother

\theoremstyle{plain}
\newtheorem{thm}{Theorem}[section]

\newtheorem{lem}[thm]{Lemma}
\newtheorem{prop}[thm]{Proposition}
\newtheorem{alg}[thm]{Algorithm}
\theoremstyle{definition}
\newtheorem{defn}[thm]{Definition}

\theoremstyle{remark}
\newtheorem{rem}[thm]{Remark}

\newtheorem{exa}[thm]{Example}
\theoremstyle{plain}

\numberwithin{equation}{section}

\newtheorem{opques}[thm]{Open Question}

\theoremstyle{plain}
\newcommand{\thistheoremname}{}
\newtheorem{genericthm}[thm]{\thistheoremname}

\newtheorem*{genericthm*}{\thistheoremname}
\newenvironment{namedthm*}[1]
  {\renewcommand{\thistheoremname}{#1}\begin{genericthm*}}
  {\end{genericthm*}}

\newcommand{\eps}{\varepsilon}

\newcommand{\D}{{\mathbb D}}

\newcommand{\R}{{\mathbb R}}

\newcommand{\C}{{\mathbb C}}

\newcommand{\Z}{{\mathbb Z}}

\newcommand{\calM}{{\mathcal M}}

\newcommand{\calL}{{\mathcal L}}

\newcommand{\dist}{\hbox{\rm dist}}

\newcommand{\calB}{{\mathcal B}}

\makeatletter
\newcommand{\vast}{\bBigg@{4}}
\newcommand{\Vast}{\bBigg@{5}}
\makeatother

\def\udot#1{\ifmmode\oalign{$#1$\crcr\hidewidth.\hidewidth}
  \else\oalign{#1\crcr\hidewidth.\hidewidth}\fi}
\def\T{\mathbb{T}}
\def\beq{\begin{equation}}
\def\eeq{\end{equation}}
\makeatletter
\newcommand{\doublewidetilde}[1]{{\mathpalette\double@widetilde{#1}}}
\newcommand{\double@widetilde}[2]{%
  \sbox\z@{$\m@th#1\widetilde{#2}$}%
  \ht\z@=.9\ht\z@\widetilde{\box\z@}}
\makeatother

\makeatletter
\def\@makefnmark{\leavevmode
  \raise.9ex\hbox{\fontsize\sf@size\z@\normalfont\tiny\@thefnmark}}
\makeatother

\usetikzlibrary{arrows.meta,calc}
\definecolor{edgeblue}{RGB}{32,86,153}
\definecolor{edgered}{RGB}{176,54,45}

\begin{document}

\linespread{1.15}\selectfont
\title[The closure of $H^\infty$ in the Bloch space and a Zygmund analogue]
{The closure of $H^\infty$ in the Bloch space and a Zygmund analogue}
\author{Bingyang Hu}
\address[Bingyang Hu]{Department of Mathematics and Statistics,
Auburn University, Auburn, Alabama 36849, U.S.A.}
\email{bzh0108@auburn.edu}
\author{Xiaojing Zhou}
\address[Xiaojing Zhou]{Department of Mathematics and Statistics,
Auburn University, Auburn, Alabama 36849, U.S.A.}
\email{xiz0003@auburn.edu}

\begin{abstract}
We give a new characterization of the closure of $H^\infty$
in the Bloch space $\calB$, consisting of analytic functions $f$
on the unit disc $\D$ such that
$$
 \sup_{z\in\D}(1-|z|^2)|f'(z)|<\infty.
$$
This resolves a longstanding problem in complex analysis posed
by Anderson, Clunie, and Pommerenke in 1974, over fifty years ago.
Our characterization is based on methods of dyadic harmonic analysis
and can be viewed as a variant of the John--Nirenberg type
characterization of the closure of $L^\infty$ in $\mathrm{BMO}$
established by Garnett and Jones in their seminal work of 1978.
Using the same method, we also characterize the closure of
Lipschitz functions in the Zygmund class, thereby resolving
another open problem posed by Nicolau and Soler i Gibert in 2018.
\end{abstract}

\date{\today}


\maketitle
\tableofcontents

\newcommand{\roomfor}[1]{\par\begingroup
  \dimen0=#1\baselineskip\relax
  \vskip0pt plus\dimen0 \penalty-100
  \vskip0pt plus-\dimen0 \vskip\dimen0
  \penalty9999 \vskip-\dimen0 \vskip0pt\endgroup}
\newcommand{\proofstep}[1]{\roomfor{4}\addvspace{.43\baselineskip}\noindent
  \textit{#1.}\enspace\ignorespaces}

\section{Introduction}\label{sec01}

Let $\D$ be the unit disc in $\C$, and let $dm$ denote normalized
arclength measure on $\T=\partial\D$. The Bloch
space $\calB$ consists of all analytic functions $f$ on $\D$ such that
$$
 \|f\|_{\calB}=\sup_{z\in\D}(1-|z|^2)|f'(z)|<\infty.
$$
It is well known that $H^\infty\subset\calB$, where $H^\infty$ denotes
the space of bounded analytic functions on $\D$ equipped with the compact--open topology. A longstanding problem in the theory of the Bloch space is to characterize the closure of $H^\infty$ in $\calB$. This problem was posed by Anderson, Clunie, and Pommerenke~\cite{ACP} in 1974, more
than fifty years ago.

\begin{opques}[Anderson--Clunie--Pommerenke]\label{20261120op01}
Which functions in $\calB$ belong to the closure of $H^\infty$ in the
Bloch norm?
\end{opques}

The analogous closure problems for $\mathrm{BMOA}$ and
$H^p\cap\calB$, $0<p<\infty$, have been answered in terms of the
level sets
$$
 \Omega_\eps(f)=\{z\in\D:(1-|z|^2)|f'(z)|>\eps\},
 \qquad \eps>0.
$$
We recall the following characterizations, with $dA$ denoting
normalized area measure on $\D$.
\begin{itemize}
\item \emph{The closure of $\mathrm{BMOA}$ in $\calB$.}
By Jones (see~\cite{GZ,Zhao}), a function $f\in\calB$
belongs to $\overline{\mathrm{BMOA}}^{\,\calB}$ if and only if
$$
 \frac{\mathbf1_{\Omega_\eps(f)}(z)}{1-|z|^2}\,dA(z)
$$
is a Carleson measure for every $\eps>0$.

\item \emph{The closure of $H^p\cap\calB$ in $\calB$.}
For $0<p<\infty$, a function $f\in\calB$ belongs to
$\overline{H^p\cap\calB}^{\,\calB}$ if and only if
\begin{equation} \label{20261120eq01}
\left(\int_{\Gamma(\zeta)\cap\Omega_\eps(f)}
              \frac{dA(z)}{(1-|z|^2)^2}\right)^{1/2}\in L^p(\T)
 \qquad\text{for every }\eps>0,
\end{equation} 
where $\Gamma(\zeta)$ is the Stolz region with vertex
$\zeta\in\T$. This characterization was obtained by
Monreal Gal\'an and Nicolau~\cite{MN} for $1<p<\infty$ and extended to
$0<p<\infty$ by Galanopoulos, Monreal Gal\'an, and Pau~\cite{GMP}.
\end{itemize}
Here, \eqref{20261120eq01} does \emph{not} extend to $p=\infty$; see~\cite[Section~4]{GMP}.

The \emph{goal} of this paper is to resolve Open Question~\ref{20261120op01}
by establishing a John--Nirenberg type characterization in the spirit
of the work of Garnett and Jones~\cite{GJ}.

\subsection{Statement of the main results}

Let $m$ be the normalized arc measure on $\T$. For a finite union $E$ of arcs of positive
total length, we write 
\begin{equation} \label{20261120eq05}
f_E=\lim_{r \to 1^{-}}\frac1{|E|}\int_E f(r\zeta)\,dm(\zeta).
\end{equation} 
The limit exists for every $f\in\calB$; see Lemma~\ref{20261120lem02}. Recall that for $f\in H^1$, this is the mean of the boundary function $f^*$ on $E$.

\begin{alg}\label{20261120alg01} 
Fix an integer $n\ge1$ and an arc $I\subseteq\T$. Here, we may identify $\T=[0, 1)$. Set
$$
 \mathcal I_0=\{I\}.
$$
For $k=1,\ldots,n$, construct $\mathcal I_k$ as follows.
\begin{list}{}{\settowidth{\labelwidth}{\textbf{Step 2.}}%
\setlength{\labelsep}{.7em}%
\setlength{\leftmargin}{\dimexpr\labelwidth+\labelsep\relax}
\setlength{\itemsep}{6pt}}

\item[\textbf{Step 1.}]
For each $J\in\mathcal I_{k-1}$, choose a finite disjoint partition of $J$ into subarcs of positive length:
$$
 J=\bigcup_{\ell=1}^{m(J)}J_\ell.
$$
The choice $m(J)=1$ is allowed, and the lengths $|J_\ell|$ need
not be equal.

\item[\textbf{Step 2.}]
Divide each $J_\ell$ into three consecutive triadic children: 
\begin{equation} \label{20261124eq31}
 J_\ell=J_\ell^{(1)}\cup J_\ell^{(2)}\cup J_\ell^{(3)},
 \qquad \textrm{with} \qquad 
|J_\ell^{(1)}|=|J_\ell^{(2)}|=|J_\ell^{(3)}|
 =\frac{|J_\ell|}{3}.
\end{equation} 
Choose $\nu(J,\ell)\in\{1,2,3\}$ independently for each pair
$(J,\ell)$, and set
\begin{equation} \label{20261124eq30}
 \mathcal I_k=
 \left\{J_\ell^{(\nu(J,\ell))}:
 J\in\mathcal I_{k-1},\ 1\le\ell\le m(J)
 \right\}.
\end{equation} 
\end{list}
Repeat the above construction for $n$ rounds and set
$$
 E:=\bigcup_{J\in\mathcal I_n}J.
$$
By the algorithm, it is clear that $|E|=3^{-n}|I|$. To this end, we denote by $\mathbf{ALG}_n(I)$ the collection of all sets $E$
obtained from $I$ after $n$ rounds of the above construction. 
\end{alg}

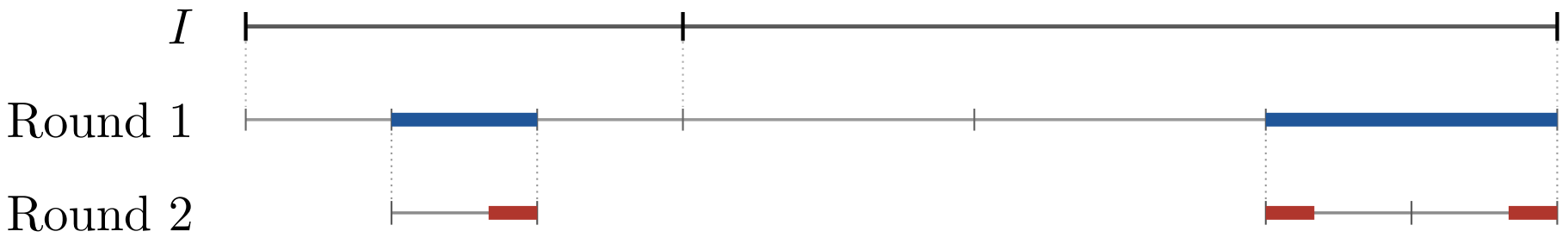
\begin{figure}[!ht]
\centering
\begin{tikzpicture}[x=1.12cm,y=.65cm,font=\small,line cap=butt]
\node[anchor=east] at (-.23,2.2) {$I$};
\node[anchor=east] at (-.23,1.1) {Round 1};
\node[anchor=east] at (-.23,0) {Round 2};

\draw[black!65,line width=.9pt] (0,2.2)--(9,2.2);
\foreach \x in {0,3,9}
 \draw[line width=.8pt] (\x,2.03)--(\x,2.37);
\foreach \x in {0,3,9}
 \draw[black!32,densely dotted] (\x,2.02)--(\x,1.25);

\draw[black!40,line width=.65pt] (0,1.1)--(9,1.1);
\foreach \x in {0,1,2,3,5,7,9}
 \draw[black!60] (\x,.97)--(\x,1.23);
\draw[edgeblue,line width=3pt]
 (1,1.1)--(2,1.1) (7,1.1)--(9,1.1);

\foreach \x in {1,2,7,9}
 \draw[black!40,densely dotted] (\x,.94)--(\x,.14);
\draw[black!45,line width=.65pt]
 (1,0)--(2,0) (7,0)--(9,0);
\foreach \x in {1,2,7,8,9}
 \draw[black!65] (\x,-.14)--(\x,.14);
\draw[edgered,line width=3pt]
 ({5/3},0)--(2,0)
 (7,0)--({22/3},0)
 ({26/3},0)--(9,0);
\end{tikzpicture}
\caption{An illustration of Algorithm~\ref{20261120alg01} with $n=2$}
\label{fig01}
\end{figure}

We refer the reader to Figure \ref{fig01} for an example of the Algorithm \ref{20261120alg01}. 

For $f\in\calB$ and $n\ge1$, define
\begin{equation}\label{20261124eq21}
 s_n(f):=
 \sup_{\substack{I\subseteq\T\\ I\ \mathrm{an\ arc}}}
 \sup_{E\in\mathbf{ALG}_n(I)}|f_E-f_I|.
\end{equation}

Let us begin with a simple example. 

\begin{exa}
For $f\in\calB$, we have
\begin{equation} \label{20261124eq22}
 s_1(f)=\sup_{J\subseteq\T}
\max_{\ell=1,2,3}|f_{J^{(\ell)}}-f_J|,
\end{equation} 
where $J^{(1)},J^{(2)},J^{(3)}$ are the consecutive thirds of $J$.

Indeed, fix an arc $I$ and a set $E\in\mathbf{ALG}_1(I)$.
By construction, we may write
$$
 I=\bigcup_{j=1}^m J_j \qquad \textrm{and} \qquad E=\bigcup_{j=1}^m K_j,
$$
where the $J_j$ partition $I$ and $K_j$ denotes the triadic child selected from $J_j$ in Step 2 of Algorithm \ref{20261120alg01}. Since $|K_j|=|J_j|/3$ and $|E|=|I|/3$, we have
$$
 f_E=\sum_{j=1}^m\frac{|J_j|}{|I|}f_{K_j}
 \qquad \textrm{and} \qquad 
 f_I=\sum_{j=1}^m\frac{|J_j|}{|I|}f_{J_j}.
$$
Consequently,
\begin{equation}\label{20261121eq01}
 f_E-f_I=\sum_{j=1}^m\frac{|J_j|}{|I|}(f_{K_j}-f_{J_j}).
\end{equation}
Using $\sum_j|J_j|/|I|=1$, by \eqref{20261121eq01}, we obtain
$$
 |f_E-f_I|\le\sum_{j=1}^m\frac{|J_j|}{|I|}|f_{K_j}-f_{J_j}|\le\max_{1\le j\le m}|f_{K_j}-f_{J_j}|\le\sup_{J\subseteq\T}
\max_{\ell=1,2,3}|f_{J^{(\ell)}}-f_J|,
$$
which implies 
$$
 s_1(f) \le \sup_{J\subseteq\T}
\max_{\ell=1,2,3}|f_{J^{(\ell)}}-f_J|.
$$

\vspace{0.1cm}

Conversely, for each arc $J$, we may leave $J$ undivided in Step~1
and select any of its triadic children in Step~2. Thus
$J^{(\ell)}\in\mathbf{ALG}_1(J)$ and
$$
 |f_{J^{(\ell)}}-f_J|\le s_1(f),\qquad \ell=1,2,3, 
$$
which proves the reverse inequality.
\end{exa}

Observe that in the above example, we have only used the existence
of the limits in \eqref{20261120eq05} for Bloch functions; however,
these limits also exist for functions in the Hardy space $H^1$.
Hence, one has to further explore
a quantitative relation between $s_n(f)$ and the Bloch seminorm. For this purpose, recall the Poisson extension for a bounded function $u \in L^\infty(\T)$ is given by 
$$
 P[u](z)=\int_\T\frac{1-|z|^2}{|\zeta-z|^2}\,u(\zeta)\,dm(\zeta).
$$
Moreover, we shall use the following notion of a harmonic
Bloch function.

\begin{defn}
Let $F=A+\overline B$, where $A,B$ are analytic on $\D$.
We call $F$ a \emph{harmonic Bloch function} if
\begin{equation} \label{20261123eq01}
 \|F\|_{\calB}
 :=\sup_{z\in\D}(1-|z|^2)
       \bigl(|A'(z)|+|B'(z)|\bigr)<\infty.
\end{equation}
Note that this seminorm is independent of the representation of $F$.
Indeed, if $A_1+\overline{B_1}=A_2+\overline{B_2}$, then
$A_1-A_2=-\overline{B_1-B_2}$ is both analytic and conjugate
analytic, hence both $A_1-A_2$ and $B_1-B_2$ must be constants. Thus $A_1'=A_2'$ and $B_1'=B_2'$.
This seminorm also agrees with the Bloch seminorm when $F$
is analytic.
\end{defn}

\begin{exa} \label{20261125exa01}
For $f\in\calB$ and $u\in L^\infty(\T)$, the function $f-P[u]$
is a harmonic Bloch function. More precisely,
$$
 \|f-P[u]\|_{\calB}
 \le\|f\|_{\calB}+2\|u\|_\infty.
$$

Indeed, for $\zeta\in\T$ and $z\in\D$, we have
$$
 \frac{1-|z|^2}{|\zeta-z|^2}
 =
 \frac1{1-z\overline\zeta}
 +\frac1{1-\overline z\zeta}-1.
$$
Substituting this identity into the Poisson formula for $P[u]$,
we obtain
$P[u]=A+\overline B$, where
\begin{equation} \label{20261129eq20}
 A(z):=\int_\T
       \left(\frac1{1-z\overline\zeta}-1\right)
       u(\zeta)\,dm(\zeta)
 \qquad \textrm{and} \qquad
 B(z):=\int_\T
       \frac{\overline{u(\zeta)}}{1-z\overline\zeta}
       \,dm(\zeta).
\end{equation}
Both $A$ and $B$ are analytic on $\D$, and
$$
 f-P[u]=(f-A)+\overline{(-B)}.
$$
Thus, it suffices to prove that
\begin{equation} \label{20261125eq02}
\|P[u]\|_{\calB}\le2\|u\|_\infty.
\end{equation} 

A direct computation shows that
\begin{equation} \label{20261128eq01}
 A'(z)=\int_\T\frac{\overline\zeta u(\zeta)}
{(1-z\overline\zeta)^2}\,dm(\zeta)
 \qquad \textrm{and} \qquad
 \overline{B'(z)}
 =\int_\T\frac{\zeta\,u(\zeta)}
{(1-\overline z\zeta)^2}\,dm(\zeta).
\end{equation} 
Using this with the fact that $|1-z\overline\zeta|=|1-\overline z\zeta|=|\zeta-z|$,
we have
$$
(1-|z|^2)\bigl(|A'(z)|+|B'(z)|\bigr)
 \le2\|u\|_\infty \int_\T\frac{1-|z|^2}{|\zeta-z|^2}\,dm(\zeta)
 =2\|u\|_\infty.
$$
This gives the desired assertion.
\end{exa}

Our first result gives a characterization for $s_n(f)$ for every $n \ge 1$ in terms of approximation by bounded harmonic functions. 

\begin{thm}\label{20261121thm01}
For every $f\in\calB$ and every integer $n\ge1$, we have
\begin{equation}\label{20261122eq01}
 s_n(f)\simeq
 \inf_{u\in L^\infty(\T)}
       \bigl(\|u\|_\infty+n\|f-P[u]\|_{\calB}\bigr).
\end{equation}
In particular,
\begin{equation}\label{20261121eq02}
 s_1(f)\simeq\|f\|_{\calB}.
\end{equation}
\end{thm}

To relate $s_n(f)$ to the distance problem in $\calB$, dividing
\eqref{20261122eq01} by $n$, we see that
\begin{equation} \label{20261129eq01}
 \frac{s_n(f)}n\simeq
 \inf_{u\in L^\infty(\T)}
 \left(\frac{\|u\|_\infty}{n}+\|f-P[u]\|_{\calB}\right).
\end{equation} 
For each fixed $u\in L^\infty(\T)$, we have
$\|u\|_\infty/n\to0$ as $n\to\infty$. Hence, the infimum on the right-hand side above
tends to the Bloch distance from $f$ to the class of bounded harmonic
functions. This naturally leads us to study the asymptotic behavior
of $s_n(f)/n$. The following theorem relates this behavior to
a solution of Open Problem \ref{20261120op01}.

\begin{thm}\label{thm:main}
Let $f\in\calB$. Then $f\in\overline{H^\infty}^{\,\calB}$ if and
only if $s_n(f)=o(n)$. More precisely,
\begin{equation}\label{eq:dist}
 \dist_{\calB}(f,H^\infty)
 \simeq\lim_{n\to\infty}\frac{s_n(f)}n
 =\inf_{k\ge1}\frac{s_k(f)}k.
\end{equation}
Here, $\dist_{\calB}(f,H^\infty)=\inf_{h\in H^\infty}\|f-h\|_{\calB}$.
\end{thm}

\begin{rem}
\begin{enumerate}
\item
In Section~\ref{sec06}, we consider an explicit example
illustrating Theorem~\ref{thm:main}. More precisely, for
$g(z)=-\log(1-z)$, we show that
$$
 \lim_{n\to\infty}\frac{s_n(g)}n=\log3
 \qquad \textrm{and} \qquad 
 \dist_{\calB}(g,H^\infty)=2.
$$
\item
Recall that in the definition of $s_n(f)$, the supremum is taken over the sets
$E\in\mathbf{ALG}_n(I)$ constructed by
Algorithm~\ref{20261120alg01}. Replacing these sets by single subarcs
$J\subset I$ of the same length $3^{-n}|I|$ does \emph{not} give a
characterization of $\overline{H^\infty}^{\,\calB}$. Indeed, the example of
Limani and Nicolau~\cite{LN} gives a function
$f\in\calB\setminus\overline{H^\infty}^{\,\calB}$ for which
\begin{equation}\label{20261122eq10}
 \lim_{n\to\infty}\frac1n
 \sup_{\substack{I,J\ {\rm arcs},\ J\subset I\\
                  |J|=3^{-n}|I|}}
                  |f_J-f_I|=0.
\end{equation}
Therefore, the selection procedure in
Algorithm~\ref{20261120alg01} is \emph{crucial} to the
characterization in Theorem~\ref{thm:main}.
We explain how to deduce \eqref{20261122eq10} from their example
in Remark~\ref{20261129rem01}.
We also refer the reader to Section~\ref{20261122sec02}
for a comparison of our characterization with the classical
theorem of Garnett and Jones~\cite{GJ} on the closure of
$L^\infty$ in the space of real-valued $\mathrm{BMO}$ functions.
\end{enumerate}
\end{rem}

\medskip 

\subsection{Comparison with Garnett and Jones} \label{20261122sec02}

Next, we recall the celebrated theorem of Garnett and Jones~\cite{GJ},
which gives a John--Nirenberg type characterization of
$\overline{L^\infty}^{\,\mathrm{BMO}}$.
As we shall see, Theorem~\ref{thm:main} can be viewed as
an analogue of their result for the closure of $H^\infty$
in the Bloch space.
Let us now turn to the details.

For $u\in L^1(\T)$ and a measurable set $E$ of positive length, write
$u_E=|E|^{-1}\int_Eu\,dm$. Recall that $u\in\mathrm{BMO}(\T)$ if
$$
 \|u\|_{\mathrm{BMO}}
 =\sup_I\frac1{|I|}\int_I|u-u_I|\,dm<\infty.
$$
For such $u$, let $\eps(u)$ be the infimum of the $\eps>0$ for
which there is a finite $C_\eps$ such that for any $I \subseteq \T$ and $\lambda>0$, there holds
\begin{equation}\label{20261122eq11}
 \frac{|\{\zeta\in I:|u(\zeta)-u_I|>\lambda\}|}{|I|}
 \le C_\eps e^{-\lambda/\eps}.
\end{equation}
By the John--Nirenberg inequality~\cite{JN}, we have $\eps(u)<\infty$.
Garnett and Jones~\cite[Corollary~1.1]{GJ} further showed that this
quantity is comparable to the distance from $u$ to $L^\infty$:
$$
 \dist_{\mathrm{BMO}}(u,L^\infty)\simeq\eps(u);
$$
see also~\cite[pp.~55--56]{MN} for the periodic form of their theorem.

To compare their theorem with Theorem~\ref{thm:main}, define
\begin{equation}\label{20261122eq12}
 T_n(u)=\sup_{I\subseteq\T}
        \sup_{\substack{E\subset I\ {\rm measurable}\\ |E|=3^{-n}|I|}}|u_E-u_I|,
\end{equation}
where $I$ ranges over arcs. 

We have the following result, which provides an alternative
formulation of the Garnett--Jones characterization
in \eqref{20261122eq11}. This also explains why we refer to Theorem~\ref{thm:main}
as a John--Nirenberg type characterization.

\begin{thm}
\label{20261122thm02}
For every real or complex $u\in\mathrm{BMO}(\T)$,
$$
 \lim_{n\to\infty}\frac{T_n(u)}n=(\log3)\eps(u).
$$
Consequently, for every $f\in\mathrm{BMOA}$,
$$
 \dist_{\mathrm{BMOA}}(f,H^\infty)
\simeq\lim_{n\to\infty}\frac{T_n(f^*)}n.
$$
Here, $f^*$ denotes the radial limit of $f\in H^1$,
defined by $f^*(\zeta)=\lim_{r\to1^-}f(r\zeta)$ for a.e. 
$\zeta\in\T$. 
The space $\mathrm{BMOA}$ consists of those $f\in H^1$ for which
$f^*\in\mathrm{BMO}(\T)$, with seminorm
$\|f\|_{\mathrm{BMOA}}:=\|f^*\|_{\mathrm{BMO}}$.
\end{thm}

Let us now make a comparison between the two distance characterizations in Theorems~\ref{thm:main} and \ref{20261122thm02}. Take any $f \in \mathrm{BMOA} \subset \calB$. Since $f\in H^1$, for every arc $I$ and every
$E\in\mathbf{ALG}_n(I)$, we have
$$
 f_E=\frac1{|E|}\int_E f^*\,dm=(f^*)_E
 \qquad \textrm{and} \qquad 
 f_I=(f^*)_I.
$$
Thus the averages appearing in $s_n(f)$ and $T_n(f^*)$ agree.
The distinction lies in the choice of $E$: for $s_n(f)$,
we use the sets constructed by Algorithm~\ref{20261120alg01},
whereas for $T_n(f^*)$, we allow every measurable subset of $I$
with measure $3^{-n}|I|$. 

Observe first that $s_n(f) \le T_n(f^*)$. Indeed, since every $E\in\mathbf{ALG}_n(I)$ satisfies
$|E|=3^{-n}|I|$, we obtain
$$
 \begin{aligned}
 s_n(f)
 &=\sup_{I \subseteq \T} \sup_{E\in\mathbf{ALG}_n(I)}
       |(f^*)_E-(f^*)_I|\\
 &\le
 \sup_{I \subseteq \T} \sup_{\substack{E\subset I\ {\rm measurable}\\
 |E|=3^{-n}|I|}}
 |(f^*)_E-(f^*)_I|=T_n(f^*),
 \end{aligned}
$$
In particular,
$$
 T_n(f^*)=o(n)\quad\Longrightarrow\quad s_n(f)=o(n).
$$
By Theorems~\ref{thm:main} and \ref{20261122thm02}, we therefore have
$$
 \overline{H^\infty}^{\,\mathrm{BMOA}}
 \subseteq
 \mathrm{BMOA}\cap\overline{H^\infty}^{\,\calB}.
$$

The following proposition shows that this inclusion is strict and therefore highlights the \emph{pivotal} role of the selection procedure in Algorithm~\ref{20261120alg01} in characterizing the closure of $H^\infty$ in $\calB$.

\begin{prop}\label{prop:strict}
There exists $F\in\mathrm{BMOA}$ such that $s_n(F)=o(n)$
as $n\to\infty$ and
$$
 T_n(F^*)\ge n\log3-\log\pi
$$
for every $n\ge1$. In particular,
$\overline{H^\infty}^{\,\mathrm{BMOA}}$
is properly contained in
$\mathrm{BMOA}\cap\overline{H^\infty}^{\,\calB}$.
\end{prop}

\medskip 

\subsection{Further application: a John--Nirenberg type characterization of $\overline{\operatorname{Lip}(\R)}^{\,\Lambda_*}$}
\label{sec:zygmund-intro}

It turns out that the selection procedure in Algorithm~\ref{20261120alg01}
also leads to John--Nirenberg type characterizations for other
closure problems. As an application, we consider the closure
of Lipschitz functions in the Zygmund class, a problem posed
by Nicolau and Soler i Gibert
in~\cite[Section~7, Problem~2]{NS}.

We first recall some definitions.

\begin{defn}
The \emph{Zygmund class} $\Lambda_*(\R)$ consists of all real continuous
functions $F$ on $\R$ such that
$$
 \|F\|_*:=
 \sup_{\substack{x\in\R\\h>0}}
 \frac{|F(x+h)-2F(x)+F(x-h)|}{h}<\infty.
$$
\end{defn}

\begin{defn}
The \emph{Lipschitz class} $\operatorname{Lip}(\R)$ consists of all
real functions $G$ on $\R$ such that
$$
 \|G\|_{\operatorname{Lip}}
 =\sup_{a<b}\frac{|G(b)-G(a)|}{b-a}<\infty.
$$
\end{defn}

Note that both $\| \cdot \|_*$ and $\| \cdot \|_{\mathrm{Lip}}$ are semi--norms. Moreover, since $\|G\|_*\le2\|G\|_{\operatorname{Lip}}$, we have
$\operatorname{Lip}(\R)\subset\Lambda_*(\R)$.
Nicolau and Soler i Gibert~\cite[Section~7, Problem~2]{NS}
posed the following question.

\begin{opques}[Nicolau--Soler i Gibert]\label{q:zygmund}
Which functions in $\Lambda_*(\R)$ belong to the closure of
$\operatorname{Lip}(\R)$ in the Zygmund seminorm?
\end{opques}

To state our result, we first introduce an analogue of the
arc means \eqref{20261120eq05} in the Zygmund setting. For a finite interval $I=[a,b]$, put
$$
 D_F(I):=\frac{F(b)-F(a)}{b-a}.
$$
If $E=\bigcup_{j=1}^m[a_j,b_j]$ is a finite union of intervals
of positive length with disjoint interiors, define
\begin{equation}\label{20261122eq13}
 D_F(E):=\frac1{|E|}
           \sum_{j=1}^m\bigl(F(b_j)-F(a_j)\bigr).
\end{equation}
Note that in the case when $F$ is locally absolutely continuous, $F' \in L_{\mathrm{loc}}^1(\R)$ and hence
$D_F(E)=\frac1{|E|}\int_E F'(x)\,dx$.

We now apply Algorithm~\ref{20261120alg01} to finite intervals
of $\R$ in place of arcs, keeping the notation
$\mathbf{ALG}_n(I)$ for the collection of the resulting sets.
For $F\in\Lambda_*(\R)$ and $n\ge1$, define
\begin{equation}\label{20261122eq14}
 \widetilde{s}_n(F):=
 \sup_{\substack{I\subset\R\\I\ \mathrm{a\ finite\ interval}}}
 \sup_{E\in\mathbf{ALG}_n(I)}
                  |D_F(E)-D_F(I)|.
\end{equation}
As before, every $E\in\mathbf{ALG}_n(I)$ satisfies
$|E|=3^{-n}|I|$.
The following theorem resolves Open Question~\ref{q:zygmund}
by giving a John--Nirenberg type characterization analogous
to that in Theorem~\ref{thm:main}.

\begin{thm}
\label{20261122thm01}
Let $F\in\Lambda_*(\R)$. Then
$F\in\overline{\operatorname{Lip}(\R)}^{\,\Lambda_*}$
if and only if $\widetilde{s}_n(F)=o(n)$. More precisely,
\begin{equation}\label{eq:zygmund-distance}
 \dist_{\Lambda_*}\bigl(F,\operatorname{Lip}(\R)\bigr)
 \simeq\lim_{n\to\infty}\frac{\widetilde{s}_n(F)}n
 =\inf_{k\ge1}\frac{\widetilde{s}_k(F)}k,
\end{equation}
where
$$
 \dist_{\Lambda_*}\bigl(F,\operatorname{Lip}(\R)\bigr)
 :=\inf_{G\in\operatorname{Lip}(\R)}\|F-G\|_*.
$$
\end{thm}

We will prove the above theorem in Section~\ref{sec05}, whose proof follows a similar spirit as those in Theorems \ref{20261121thm01} and \ref{thm:main}.

\medskip 

The rest of the paper is organized as follows.
In Section~\ref{sec02}, we prove Theorem~\ref{20261121thm01},
which relates $s_n(f)$ to approximation by bounded harmonic functions.
In Section~\ref{sec03}, we pass from harmonic to analytic approximation
and complete the proof of Theorem~\ref{thm:main}.
In Section~\ref{sec04}, we establish the corresponding characterization
in $\mathrm{BMOA}$ and prove the strict inclusion in
Proposition~\ref{prop:strict}.
In Section~\ref{sec05}, we prove the analogous approximation theorem
for the Zygmund class.
Finally, in Section~\ref{sec06}, we compute the growth of $s_n(g)$
and the Bloch distance from $g(z)=-\log(1-z)$ to $H^\infty$.

Throughout this paper, for any two nonnegative quantities $A$ and $B$, we write $A \lesssim B$ if there exists a positive constant $C$, independent of $A$ and $B$, such that $A \leq CB$. We say $A \simeq B$ if both $A \lesssim B$ and $B \lesssim A$ hold.

\bigskip 

\section{Proof of Theorem~\ref{20261121thm01}}
\label{sec02}

\subsection{Arc means and their elementary estimates}
\label{subsec:arc-means}

We begin by establishing the existence and some basic properties of
the average \eqref{20261120eq05}. Here, with a slight abuse of notation, we identify an arc $I$
with an interval $[a,b]$ via the parametrization
$x\mapsto e^{2\pi ix}$, so that $|I|=b-a$.

\begin{lem}\label{20261120lem02}
Let $F$ be a harmonic Bloch function. For every arc $I$ of
positive length, the limit
$$
 F_I:=\lim_{r\to1^-}\frac1{|I|}
                    \int_I F(r\zeta)\,dm(\zeta)
$$
exists. Moreover, for $I=[a,b]$, set\footnote{Here, $z_I$
is the midpoint of the upper roof $r=1-|I|$ of the Carleson
tent $\{r\zeta:\zeta\in I,\ 1-|I|<r<1\}$ associated with $I$.}
$z_I:=(1-|I|)e^{\pi i(a+b)}$.
Then
\begin{equation}\label{20261123eq22}
 |F_I-F(z_I)|\lesssim\|F\|_{\calB}.
\end{equation}
\end{lem}

\begin{proof}
It suffices to consider the analytic case $F=f\in\calB$.
Replacing $f$ by $f-f(0)$ if necessary, we may also assume
that $f(0)=0$.

We first prove that the limit defining $f_I$ exists.
For $1/2\le r<s<1$, we have
\begin{align}
 \int_a^b
 \bigl(f(se^{2\pi ix})-f(re^{2\pi ix})\bigr)\,dx
 &=\int_r^s\int_a^b
       e^{2\pi ix}f'(te^{2\pi ix})\,dx\,dt
       \nonumber\\
 &=\frac1{2\pi i}\int_r^s
       \frac{f(te^{2\pi ib})-f(te^{2\pi ia})}{t}\,dt.
       \label{20261123eq20}
\end{align}
Since $f(0)=0$, we also have
$$
 |f(t\zeta)|
 \le\int_0^t|f'(u\zeta)|\,du
 \le\frac{\|f\|_{\calB}}2\log\frac{1+t}{1-t},
 \qquad \zeta\in\T.
$$
Substituting this estimate into \eqref{20261123eq20}
and using $t\ge1/2$, we obtain
\begin{align}
 \left|\int_a^b
 \bigl(f(se^{2\pi ix})-f(re^{2\pi ix})\bigr)\,dx\right|
 &\le\frac1{2\pi}\int_r^s
       \frac{|f(te^{2\pi ib})|+|f(te^{2\pi ia})|}{t}\,dt
       \nonumber\\
 &\lesssim\|f\|_{\calB}
       \int_r^1\log\frac2{1-t}\,dt.
       \label{20261123eq21}
\end{align}
The last expression tends to zero as $r\to1^-$, uniformly
in $s\in(r,1)$ and in $a,b$. Thus, for each fixed arc $I$,
the limit defining $f_I$ exists.

\vspace{0.1cm}

Next, we prove \eqref{20261123eq22}. Fix $I=[a,b]$ and
set $\rho=1-|I|/2$. By the triangle inequality,
\begin{equation}\label{20261123eq23}
 |f_I-f(z_I)| \le
 \sup_{a\le x\le b}|f(\rho e^{2\pi ix})-f(z_I)|+\left|f_I-\frac1{|I|}\int_a^b
f(\rho e^{2\pi ix})\,dx\right|.
\end{equation}
We begin by estimating the first term in
\eqref{20261123eq23}. For $a\le x\le b$, we have
\begin{align*}
 |f(\rho e^{2\pi ix})-f(z_I)|
 &\le
 |f(\rho e^{2\pi ix})-f(\rho e^{\pi i(a+b)})|
 +|f(\rho e^{\pi i(a+b)})-f(z_I)|\\
 &\le
 \left(
 \frac{\pi\rho|I|}{1-\rho^2}
 +\int_{1-|I|}^{\rho}\frac{dt}{1-t^2}
 \right)\|f\|_{\calB}
 \lesssim\|f\|_{\calB},
\end{align*}
where we used $1-\rho=|I|/2$ in the last inequality.
Consequently,
\begin{equation}\label{20261123eq25}
 \sup_{a\le x\le b}|f(\rho e^{2\pi ix})-f(z_I)|
 \lesssim\|f\|_{\calB}.
\end{equation}

To estimate the second term in \eqref{20261123eq23}, first note that for $\rho<r<1$, we have
$$
 \begin{aligned}
 \frac1{|I|}\int_a^b
 \bigl(f(re^{2\pi ix})-f(\rho e^{2\pi ix})\bigr)\,dx
 &=\frac1{|I|}\int_\rho^r\int_a^b
       e^{2\pi ix}f'(te^{2\pi ix})\,dx\,dt\\
 &=\frac1{2\pi i|I|}\int_\rho^r
       \frac{f(te^{2\pi ib})-f(te^{2\pi ia})}{t}\,dt.
 \end{aligned}
$$
Taking absolute values and letting $r\to1^-$, we obtain
\begin{equation}\label{20261123eq24}
 \left|f_I-\frac1{|I|}\int_a^b
                  f(\rho e^{2\pi ix})\,dx\right|
 \le\frac1{2\pi|I|}
       \int_\rho^1
       \frac{|f(te^{2\pi ib})-f(te^{2\pi ia})|}{t}\,dt.
\end{equation}
To estimate the integral in \eqref{20261123eq24}, observe
that, for $\rho<t<1$,
$$
 \begin{aligned}
 |f(te^{2\pi ib})-f(te^{2\pi ia})|
 &\le
 |f(\rho e^{2\pi ib})-f(\rho e^{2\pi ia})|
 +2\|f\|_{\calB}\int_\rho^t\frac{ds}{1-s^2}\\
 &\lesssim
 \|f\|_{\calB}
 \left(1+\log\frac{1-\rho}{1-t}\right).
 \end{aligned}
$$
Here we used \eqref{20261123eq25} in the last estimate above. Substituting this bound into \eqref{20261123eq24}
and using $\rho\ge1/2$, we obtain
\begin{align*}
 \left|f_I-\frac1{|I|}\int_a^b
                  f(\rho e^{2\pi ix})\,dx\right|
 &\lesssim
 \frac{\|f\|_{\calB}}{|I|}
 \int_\rho^1
       \left(1+\log\frac{1-\rho}{1-t}\right)\,dt\\
 &=\frac{2(1-\rho)}{|I|}\|f\|_{\calB}
 =\|f\|_{\calB}.
\end{align*}
Combining this estimate with \eqref{20261123eq23} and
\eqref{20261123eq25}, we obtain \eqref{20261123eq22}
in the analytic case.

Finally, for $F=A+\overline B$ being a harmonic Bloch function, we apply the above
argument to $A$ and $B$ and use
$\|A\|_{\calB}+\|B\|_{\calB}\le2\|F\|_{\calB}$.
This completes the proof.
\end{proof}

\begin{rem}\label{20261129rem01}
As an application of Lemma~\ref{20261120lem02}, we prove
\eqref{20261122eq10}. By Limani and Nicolau~\cite[Theorem~1.4]{LN},
there exists $f\in\calB\setminus\overline{H^\infty}^{\,\calB}$
such that, for every $\eta>0$,
$$
 |f(z)-f(w)|\le C_\eta+\eta d(z,w),
 \qquad z,w\in\D,
$$
where $C_\eta<\infty$ and $d$ denotes the hyperbolic distance on $\D$
associated with the length element $|dz|/(1-|z|^2)$.

Fix $n\ge1$ and arcs $J\subset I$ with $|J|=3^{-n}|I|$.
By \eqref{20261123eq22}, we have
\begin{align*}
 |f_J-f_I|
 &\le |f_J-f(z_J)|+|f(z_J)-f(z_I)|+|f(z_I)-f_I|\\
 &\lesssim \|f\|_{\calB}+C_\eta+\eta d(z_J,z_I).
\end{align*}
To estimate $d(z_J,z_I)$, join $z_I$ to $z_J$ by an arc
on $|z|=1-|I|$ followed by a radial segment. Integrating along this contour, and using the fact that the angle between the radii through
the midpoints of $I$ and $J$ is at most $\pi|I|$, we have
\begin{align*}
 d(z_J,z_I)
 &\le \int_0^{\pi|I|}
       \frac{1-|I|}{1-(1-|I|)^2}\,d\theta
       +\int_{1-|I|}^{1-|J|}\frac{dr}{1-r^2}\\
 & \le \frac{\pi(1-|I|)}{2-|I|}
       +\int_{1-|I|}^{1-|J|}
          \frac{dr}{1-r}\\
 &\le\frac{\pi}{2}
       +\int_{1-|I|}^{1-|J|}\frac{dr}{1-r}=\frac{\pi}{2}+\log\frac{|I|}{|J|}
 =\frac{\pi}{2}+n\log3.
\end{align*}
Hence, 
$$
 \frac1n
 \sup_{\substack{I,J\text{ arcs},\ J\subset I\\|J|=3^{-n}|I|}}
       |f_J-f_I|
 \lesssim \frac{\|f\|_{\calB}+C_\eta}{n}
       +\eta\left(\frac1n+\log3\right).
$$
Letting $n\to\infty$ and then $\eta\to0^+$ proves
\eqref{20261122eq10}.
\end{rem}

\begin{lem}\label{20261124lem01a}
Let $F$ be a harmonic Bloch function. For each $N\ge1$, let
$$
 \T=\bigcup_{j=1}^{m_N}J_{N,j}
$$
be a finite partition into arcs of positive length with disjoint
interiors, and define
$$
 v_N(\zeta):=
 \sum_{j=1}^{m_N}F_{J_{N,j}}\mathbf1_{J_{N,j}}(\zeta),
 \qquad \zeta\in\T.
$$
If
$$
 \max_{1\le j\le m_N}|J_{N,j}|\longrightarrow0
 \qquad\textrm{as }N\to\infty,
$$
then $P[v_N]\to F$ locally uniformly on $\D$; that is,
$$
 \lim_{N\to\infty}
 \sup_{|z|\le r}|P[v_N](z)-F(z)|=0
 \qquad\textrm{for every }0<r<1.
$$
\end{lem}

\begin{proof}
We may again assume that $F(0)=0$. For $0\le x\le1$, define
$$
 U(x):=\lim_{\rho\to1^-}
             \int_0^x F(\rho e^{2\pi it})\,dt.
$$
Here we collect some basic properties of $U$.
\begin{enumerate}
\item [$\bullet$] By \eqref{20261123eq21},  $U$ is uniformly continuous on $[0, 1]$.

\item [$\bullet$] By the mean value property and $F(0)=0$, we have
$U(0)=U(1)=0$. Then, we extend $U$ periodically to $\R$.

\item  [$\bullet$] For every arc $I=[a,b]$, we have $U(b)-U(a)=|I|F_I$. 
\end{enumerate}

We claim that, for every $0<r<1$,
\begin{equation}\label{20261124eq01}
 \sup_{|z|\le r}|P[v_N](z)-F(z)|
 \lesssim_r
 \max_{1\le j\le m_N}
 \sup_{x,y\in J_{N,j}}|U(x)-U(y)|.
\end{equation}
Since $U$ is uniformly continuous and the largest partition
length tends to zero, the right-hand side of \eqref{20261124eq01} tends to zero.
Thus it remains to prove \eqref{20261124eq01}.

Fix $N\ge1$ and write $J_{N,j}=[a_j,b_j]$. Since $v_N(e^{2\pi ix})=F_{J_{N,j}}, x\in[a_j,b_j]$, by the Poisson formula, we have
\begin{align*}
 P[v_N](z)-F(z)
 &=\lim_{\rho\to1^-}\bigl(P[v_N](z)-F(\rho z)\bigr)\\
 &=\lim_{\rho\to1^-}
   \sum_{j=1}^{m_N}\int_{a_j}^{b_j}
   \bigl(F_{J_{N,j}}-F(\rho e^{2\pi ix})\bigr)
   \frac{1-|z|^2}{|e^{2\pi ix}-z|^2}\,dx.
\end{align*}
For $0<\rho<1$, integrating by parts on each interval
$[a_j,b_j]$, we obtain
\begin{align} \label{20261124eq02}
 P[v_N](z)-F(\rho z)
 &=\sum_{j=1}^{m_N}
   \left(
   (b_j-a_j)F_{J_{N,j}}
   -\int_{a_j}^{b_j}F(\rho e^{2\pi it})\,dt
   \right)
   \frac{1-|z|^2}{|e^{2\pi ib_j}-z|^2} \nonumber \\
 &\quad+\sum_{j=1}^{m_N}\int_{a_j}^{b_j}
   \left(
   \int_{a_j}^{x}F(\rho e^{2\pi it})\,dt
   -(x-a_j)F_{J_{N,j}}
   \right)
   \frac{d}{dx}
   \left(\frac{1-|z|^2}{|e^{2\pi ix}-z|^2}\right)\,dx.
\end{align} 
Observe that by \eqref{20261123eq21}, the first sum in \eqref{20261124eq02} tends to zero as $\rho\to1^-$. Therefore, letting $\rho \to 1^{-}$ in  \eqref{20261124eq02}, we obtain
\begin{align*}
 P[v_N](z)-F(z)
 =\sum_{j=1}^{m_N}\int_{a_j}^{b_j}\left(
U(x)-U(a_j)-\frac{x-a_j}{b_j-a_j}\bigl(U(b_j)-U(a_j)\bigr) \right) \cdot 
\frac{d}{dx} \left(\frac{1-|z|^2}{|e^{2\pi ix}-z|^2}\right)\,dx.
\end{align*}
Since $0\le(x-a_j)/(b_j-a_j)\le1$ on $[a_j,b_j]$,
it follows that
\begin{align*}
 |P[v_N](z)-F(z)|
 &\le\sum_{j=1}^{m_N}\int_{a_j}^{b_j}
   \left( |U(x)-U(a_j)|
   +\frac{x-a_j}{b_j-a_j}|U(b_j)-U(a_j)|
   \right)\cdot \left| \frac{d}{dx}
   \left(\frac{1-|z|^2}{|e^{2\pi ix}-z|^2}\right) \right|\,dx\\
 &\lesssim \sum_{j=1}^{m_N}
   \left(\sup_{s,t\in[a_j,b_j]}|U(s)-U(t)|\right) \cdot 
   \int_{a_j}^{b_j}
   \left|\frac{d}{dx}
   \left(\frac{1-|z|^2}{|e^{2\pi ix}-z|^2}\right)
   \right|\,dx\\
 &\lesssim \left(\max_{1\le j\le m_N}
   \sup_{s,t\in[a_j,b_j]}|U(s)-U(t)|
   \right) \cdot \int_0^1\left|\frac{d}{dx}
   \left(\frac{1-|z|^2}{|e^{2\pi ix}-z|^2}\right)
   \right|\,dx.
\end{align*}
For every fixed $0<r<1$, the last integral above is bounded uniformly
for $|z|\le r$. Therefore,
$$
 \sup_{|z|\le r}|P[v_N](z)-F(z)|
 \lesssim_r
 \max_{1\le j\le m_N}
 \sup_{s,t\in[a_j,b_j]}|U(s)-U(t)|,
$$
which proves \eqref{20261124eq01}.
This completes the proof.
\end{proof}

By Lemma~\ref{20261120lem02}, the averages in
\eqref{20261120eq05} are also well defined for harmonic Bloch
functions. In particular, if
$E=\bigcup_{j=1}^mJ_j$ is a finite union of arcs of positive
length with disjoint interiors, then
\begin{equation} \label{20261125eq01}
 F_E=\sum_{j=1}^m\frac{|J_j|}{|E|}F_{J_j}.
\end{equation} 
We therefore define $s_n(F)$ by \eqref{20261124eq21}, with $f$
replaced by $F$. The following lemma gives some structural properties for these quantities.

\begin{lem}\label{20261124lem01}
Let $F$ be a harmonic Bloch function. For all integers
$n,m\ge1$, we have
\begin{equation}\label{20261124eq25}
 s_1(F)\lesssim\|F\|_{\calB},\qquad
 s_n(F)\le s_{n+1}(F),\qquad \textrm{and} \qquad 
 s_{n+m}(F)\le s_n(F)+s_m(F).
\end{equation}
Consequently,
\begin{equation}\label{20261124eq23}
 s_n(F)\le n s_1(F)\lesssim n\|F\|_{\calB}.
\end{equation}
Moreover, 
\begin{equation}\label{20261124eq24}
 \lim_{n\to\infty}\frac{s_n(F)}n
 =\inf_{k \ge1}\frac{s_k (F)}k.
\end{equation} 
\end{lem}

\begin{proof}
We first prove the estimate for $s_1(F)$. By \eqref{20261124eq22}, we have
$$
s_1(F)=\sup_{J \subseteq \T} \max_{\ell=1,2,3} |F_{J^{(\ell)}}-F_J|.
$$
Take any arc $J$ and one of its triadic children $K$.
By \eqref{20261123eq22}, we obtain
\begin{align*}
 |F_K-F_J|
 &\le |F_K-F(z_K)|+|F(z_K)-F(z_J)|
       +|F(z_J)-F_J|\\
 &\lesssim \|F\|_{\calB}+|F(z_K)-F(z_J)|.
\end{align*}
Thus it remains to estimate $|F(z_K)-F(z_J)|$.

Since $|K|=|J|/3$, the midpoints of $J$ and $K$ differ
by an angle of at most $2\pi|K|$. We connect $z_J$ to $z_K$ by a radial segment followed by an
arc on the circle $|z|=1-|K|$. Then by the definition of $\|F\|_{\calB}$, we have
\begin{align*}
|F(z_K)-F(z_J)|
&\lesssim \left(
 \int_{1-|J|}^{1-|K|}\frac{dt}{1-t^2}
 +\frac{(1-|K|)|K|}{1-(1-|K|)^2}
 \right) \cdot \|F\|_{\calB}\\
 &\lesssim \left( \log\frac{|J|}{|K|}
 +\frac{1-|K|}{2-|K|} \right) \cdot \|F\|_{\calB} \lesssim \|F\|_{\calB},
\end{align*}
which gives the first inequality in \eqref{20261124eq25}.

\medskip

Next, we prove the monotonicity estimate $s_n(F)\le s_{n+1}(F)$. Take any arc $I$ and
$S\in\mathbf{ALG}_n(I)$. Write
$$
S=\bigcup_{J\in\mathcal I_n}J,
$$
where $\mathcal I_n$ is the collection of arcs obtained after
the $n$th round selection of Algorithm~\ref{20261120alg01}.
We now apply one
more round of the Algorithm~\ref{20261120alg01} to $S$. More precisely, for each
$i=1,2,3$, we leave every $J\in\mathcal I_n$ undivided in
Step~1 and select its $i$th triadic child $J^{(i)}$ in Step~2; see~\eqref{20261124eq31}. In this way, we obtain
$$
 S_i:=\bigcup_{J\in\mathcal I_n}J^{(i)},
 \qquad i=1,2,3.
$$
Then $S_i\in\mathbf{ALG}_{n+1}(I)$, and
$$
 S=S_1\cup S_2\cup S_3,\qquad
 |S_i|=\frac{|S|}{3},\qquad \textrm{and} \qquad 
 F_S=\frac13\sum_{i=1}^3F_{S_i}.
$$
Consequently,
$$
 |F_S-F_I|=\left|\frac13\sum_{i=1}^3(F_{S_i}-F_I)\right|\le\frac13\sum_{i=1}^3|F_{S_i}-F_I| \le s_{n+1}(F).
$$
Taking the supremum over $I$ and
$S\in\mathbf{ALG}_n(I)$ proves the desired monotonicity.

\medskip

We now prove the subadditivity estimate $s_{n+m}(F) \le s_n(F)+s_m(F)$. Fix $E\in\mathbf{ALG}_{n+m}(I)$, and let
$\mathcal I_0,\ldots,\mathcal I_{n+m}$ be the successive
families of arcs obtained in Algorithm~\ref{20261120alg01},
with
$$
 \mathcal I_0=\{I\},
 \qquad \textrm{and} \qquad 
 E=\bigcup_{J\in\mathcal I_{n+m}}J.
$$
Let
$$
 S:=\bigcup_{J\in\mathcal I_n}J
$$
be the set obtained after the first $n$ rounds.
For each $J\in\mathcal I_n$, let $E_J$ be the union of
the arcs selected from $J$ during the remaining $m$ rounds.
Then
$$
 S\in\mathbf{ALG}_n(I),\qquad
 E_J\in\mathbf{ALG}_m(J),\qquad \textrm{and} \qquad 
 E=\bigcup_{J\in\mathcal I_n}E_J.
$$
Moreover, one also has
$$
 |E_J|=3^{-m}|J|,\qquad
 |E|=3^{-m}|S|,\qquad \textrm{and} \qquad 
 \frac{|E_J|}{|E|}=\frac{|J|}{|S|}.
$$
Using the above identities with \eqref{20261125eq01}, we see that 
$$
 \begin{aligned}
 |F_E-F_I|
 &=\left|
 F_S-F_I+
 \sum_{J\in\mathcal I_n}
 \frac{|J|}{|S|}(F_{E_J}-F_J)
 \right|\\
 &\le |F_S-F_I|
 +\sum_{J\in\mathcal I_n}
       \frac{|J|}{|S|}|F_{E_J}-F_J|\\
 &\le s_n(F)+
       \sum_{J\in\mathcal I_n}\frac{|J|}{|S|}s_m(F)\\
 &=s_n(F)+s_m(F).
 \end{aligned}
$$
Taking the supremum over $I$ and
$E\in\mathbf{ALG}_{n+m}(I)$ proves the last inequality
in \eqref{20261124eq25}. Moreover, 
applying this estimate repeatedly, we obtain \eqref{20261124eq23}.

\medskip

Finally, fix $k\ge1$. For $n\ge k$, choose the integer $q\ge1$ such that
$qk\le n<(q+1)k$. By \eqref{20261124eq25}, we have
$$
 \frac{s_n(F)}n
 \le\frac{s_{(q+1)k}(F)}{qk}
 \le\frac{q+1}{q} \cdot \frac{s_k(F)}k.
$$
Letting $n\to\infty$, and hence $q\to\infty$, we obtain
$$
 \limsup_{n\to\infty}\frac{s_n(F)}n
 \le\frac{s_k(F)}k.
$$
Since $k$ is arbitrary, it follows that
$$
 \limsup_{n\to\infty}\frac{s_n(F)}n
 \le\inf_{k\ge1}\frac{s_k(F)}k
 \le\liminf_{n\to\infty}\frac{s_n(F)}n.
$$
This finishes the proof of \eqref{20261124eq24}. 
\end{proof}

\medskip 

\subsection{Proof of
Theorem~\ref{20261121thm01}, Part I: Reduction to a bounded approximation}

We now return to the proof of
Theorem~\ref{20261121thm01}. Fix $f\in\calB$ and $n\ge1$.
Our aim is to show that
$$
 s_n(f)\simeq
 \inf_{u\in L^\infty(\T)}
       \bigl(\|u\|_\infty+n\|f-P[u]\|_{\calB}\bigr).
$$
For the upper bound, take any $u\in L^\infty(\T)$.
By Example~\ref{20261125exa01}, $f-P[u]$ is a harmonic
Bloch function. We first estimate $s_n(P[u])$. Note that
$P[u](r\,\cdot)\to u$ in $L^1(\T)$ as $r\to1^-$.
Thus, for every arc $I$ and every $E\in\mathbf{ALG}_n(I)$,
we have
$$
|(P[u])_E-(P[u])_I|=\left|\frac1{|E|}\int_Eu\,dm
-\frac1{|I|}\int_Iu\,dm\right|\lesssim \|u\|_\infty.
$$
Taking the supremum over $I$ and $E \in \mathbf{ALG}_n(I)$, we have
$s_n(P[u])\lesssim \|u\|_\infty$.
Consequently, by
\eqref{20261124eq23} and \eqref{20261124eq25}, 
\begin{align}\label{20261124eq20}
 s_n(f) &\le s_n(P[u])+s_n(f-P[u]) \nonumber \\
 &\lesssim \|u\|_\infty+n s_1(f-P[u]) \nonumber \\
 &\lesssim\|u\|_\infty+n\|f-P[u]\|_{\calB}.
 \end{align}
Taking the infimum over $u\in L^\infty(\T)$ gives
the upper bound in \eqref{20261122eq01}.

\medskip 

For the reverse inequality, we need to construct a bounded function whose
Poisson integral approximates $f$ with error at most a constant
multiple of $s_n(f)/n$. We have the following. 

\begin{lem}\label{20261125lem01}
Let $F$ be a real-valued harmonic Bloch function, and let $n\ge1$.
There exists a real function $u\in L^\infty(\T)$ such that
\begin{equation}\label{20261126eq01}
 \|u\|_\infty\le s_n(F)
 \qquad \textrm{and} \qquad 
 \|F-P[u]\|_{\calB}\lesssim\frac{s_n(F)}n.
\end{equation}
\end{lem}

Temporarily assuming the above lemma, we complete the proof of Theorem~\ref{20261121thm01}.

\begin{proof}[Proof of Theorem~\ref{20261121thm01} assuming
Lemma~\ref{20261125lem01}]
First, note that
$$
 s_n(\operatorname{Re}f)\le s_n(f),
 \qquad \textrm{and} \qquad s_n(\operatorname{Im}f)\le s_n(f).
$$
Apply Lemma~\ref{20261125lem01} to $\textrm{Re} f$ and $\textrm{Im} f$,
and denote the resulting bounded functions by $u_1$ and $u_2$, respectively.  For $u=u_1+iu_2$, we obtain
$$
 \|u\|_\infty \le\|u_1\|_\infty+\|u_2\|_\infty\le2s_n(f)
$$
and
$$
\|f-P[u]\|_{\calB} \le\|\operatorname{Re}f-P[u_1]\|_{\calB}+\|\operatorname{Im}f-P[u_2]\|_{\calB} \lesssim\frac{s_n(f)}n.
$$
It follows that
$$
 \inf_{v\in L^\infty(\T)}
       \bigl(\|v\|_\infty+n\|f-P[v]\|_{\calB}\bigr)
 \le\|u\|_\infty+n\|f-P[u]\|_{\calB}
 \lesssim s_n(f).
$$
Together with \eqref{20261124eq20}, this proves
\eqref{20261122eq01}.

Finally, to obtain the assertion for $n=1$, observe that, by
\eqref{20261125eq02},
$$
 \|f\|_{\calB}\le\|f-P[u]\|_{\calB}+2\|u\|_\infty
 \qquad\text{for every }u\in L^\infty(\T).
$$
Taking the infimum and applying \eqref{20261122eq01} with $n=1$,
we obtain $\|f\|_{\calB}\lesssim s_1(f)$. The reverse inequality
was proved in Lemma~\ref{20261124lem01}.
\end{proof}

\medskip 

\subsection{Proof of Theorem~\ref{20261121thm01},
Part II: The discretization lemma}
\label{subsec:assigned-means}

Now we turn to the proof of Lemma~\ref{20261125lem01}.
Fix a real-valued harmonic Bloch function $F$ and an integer
$n\ge1$. We need to construct a real function
$u\in L^\infty(\T)$ satisfying \eqref{20261126eq01}.

For this purpose, we consider the following shifted triadic
grids on $\T=[0,1)$: for $\alpha\in[0,1)$ and $j\ge0$, define
$$
 \mathcal D_j^\alpha:=
 \left\{[\alpha+q3^{-j},\alpha+(q+1)3^{-j}):
 q=0,\ldots,3^j-1\right\},
$$
where the endpoints are taken modulo one.
Then $\{\mathcal D_j^\alpha\}_{j\ge0}$ forms the triadic grid
with base point $\alpha$. In particular,
$\mathcal D_0^\alpha=\{\T\}$.

We need the following discretization lemma.

\begin{lem}\label{20261126lem02}\label{lem:grid}
Let $F$ be a real-valued harmonic Bloch function, and let
$n\ge1$. For every $\alpha\in[0,1)$, there are real numbers
$r_J$, defined for all $J\in\mathcal D_j^\alpha$ and $j\ge0$,
such that $r_\T=F_\T$ and
\begin{equation} \label{20261126eq02}
 |r_J-F_J| \le s_n(F),
 \qquad r_J=\frac13\sum_{i=1}^3r_{J^{(i)}}, \qquad \textrm{and} \qquad 
 |r_{J^{(i)}}-r_J|\le\frac{2s_n(F)}n,
 \quad i=1,2,3.
\end{equation} 
\end{lem}

\begin{proof}
Fix $\alpha\in[0,1)$ and $n \ge 1$. We choose the numbers $r_J$ by induction
on the generation. Since $\mathcal D_0^\alpha=\{\T\}$, we set
$r_\T=F_\T$. Suppose that the numbers $r_J$ have been chosen up to
generation $j$. For each $J\in\mathcal D_j^\alpha$, we now
choose the numbers $r_{J^{(1)}},r_{J^{(2)}},r_{J^{(3)}}$
corresponding to its three triadic children as follows.

For every grid arc $I$, put $\mathbf{ALG}_0(I)=\{I\}$ and define
$$
 \mathcal R_I:=
 \left[
 \frac1n\sum_{k=0}^{n-1}
       \sup_{E\in\mathbf{ALG}_k(I)}F_E-s_n(F),\;
 \frac1n\sum_{k=0}^{n-1}
       \inf_{E\in\mathbf{ALG}_k(I)}F_E+s_n(F)
 \right].
$$
Here, we carry out the induction with an additional requirement
$r_I\in\mathcal R_I$ for every arc whose value has been chosen.
We first show that with such an extra requirement, one still has $|r_I-F_I| \le s_n(F)$.

Indeed, for every grid arc $I$ and every $0\le k\le n$, we claim that
\begin{equation}
 F_I-s_n(F)\le
 \inf_{E\in\mathbf{ALG}_k(I)}F_E
 \le F_I\le
 \sup_{E\in\mathbf{ALG}_k(I)}F_E
 \le F_I+s_n(F).
 \label{20261126eq03}
\end{equation}
The case $k=0$ is immediate. For $1\le k\le n$,
let $I_1,\ldots,I_{3^k}$ be the triadic subarcs of $I$
of length $3^{-k}|I|$. Each $I_\ell$ belongs to
$\mathbf{ALG}_k(I)$, and these arcs partition $I$. Hence
$$
 \inf_{E\in\mathbf{ALG}_k(I)}F_E
 \le \min_{1\le\ell\le3^k}F_{I_\ell}
 \le 3^{-k}\sum_{\ell=1}^{3^k}F_{I_\ell}
 =F_I \le \max_{1 \le \ell \le 3^k} F_{I_\ell}
 \le\sup_{E\in\mathbf{ALG}_k(I)}F_E.
$$
Moreover, by the definition of $s_k(F)$ and
\eqref{20261124eq25},
$$
 |F_E-F_I|\le s_k(F)\le s_n(F),
 \qquad E\in\mathbf{ALG}_k(I).
$$
Taking the infimum and supremum over $E$ proves the remaining
inequalities in \eqref{20261126eq03}.

By \eqref{20261126eq03} and the definition of $\mathcal R_I$,
we obtain
\begin{equation}
 F_I\in\mathcal R_I
 \subseteq[F_I-s_n(F),F_I+s_n(F)].
 \label{eq:grid-interval}
\end{equation}
In particular, $r_\T=F_\T\in\mathcal R_\T$, so the additional
requirement holds at generation zero. We therefore assume
that it holds for the values already chosen up to generation
$j$. In particular, the fixed value $r_J$ belongs to
$\mathcal R_J$.

We next show how this condition allows us to choose $r_{J^{(1)}},r_{J^{(2)}},r_{J^{(3)}}$. We begin with some easy observations. 
\begin{enumerate}
\item [$\bullet$] First, for $k\ge1$ and
$E_i\in\mathbf{ALG}_k(J^{(i)})$, $i=1,2,3$, we observe that
$$
 E_1\cup E_2\cup E_3\in\mathbf{ALG}_k(J),
 \qquad
 F_{E_1\cup E_2\cup E_3}=\frac13\sum_{i=1}^3F_{E_i}.
$$
Indeed, this follows by combining the partitions
used to construct the three sets $E_i$ into a partition of $J$.

\item [$\bullet$] Second, if $E\in\mathbf{ALG}_k(J^{(i)})$, then
$E\in\mathbf{ALG}_{k+1}(J)$. To see this, we first leave $J$
undivided in the first round of Algorithm \ref{20261120alg01} and select $J^{(i)}$, and then perform the $k$ rounds that produce $E$.

\end{enumerate}
Therefore, we have 
\begin{equation} \label{20261127eq01}
 \frac13\sum_{i=1}^3
 \sup_{E\in\mathbf{ALG}_k(J^{(i)})}F_E
\le\sup_{E\in\mathbf{ALG}_k(J)}F_E, \qquad 
 \sup_{E\in\mathbf{ALG}_k(J^{(i)})}F_E \le\sup_{E\in\mathbf{ALG}_{k+1}(J)}F_E, 
\end{equation}
and 
\begin{equation}\label{20261127eq02}
 \frac13\sum_{i=1}^3
 \inf_{E\in\mathbf{ALG}_k(J^{(i)})}F_E
\ge\inf_{E\in\mathbf{ALG}_k(J)}F_E, \qquad 
 \inf_{E\in\mathbf{ALG}_k(J^{(i)})}F_E
 \ge\inf_{E\in\mathbf{ALG}_{k+1}(J)}F_E.
\end{equation}
These inequalities also hold for $k=0$, since
$F_J=\frac13\sum_{i=1}^3F_{J^{(i)}}$ and
$J^{(i)}\in\mathbf{ALG}_1(J)$. 

Summing the first inequalities in \eqref{20261127eq01}
and \eqref{20261127eq02} over $k=0,\ldots,n-1$,
and using the fact that $r_J\in\mathcal R_J$, we obtain
\begin{equation}  \label{20261127eq03}
 \frac13\sum_{i=1}^3\inf\mathcal R_{J^{(i)}}
 \le\inf\mathcal R_J
 \le r_J \le\sup\mathcal R_J
 \le\frac13\sum_{i=1}^3\sup\mathcal R_{J^{(i)}}.
\end{equation}
This estimate will be used to choose $r_{J^{(i)}}$ such that $r_J=\frac{1}{3}\sum_{i=1}^3 r_{J^{(i)}}$. 

On the other hand, by the second estimates in both \eqref{20261127eq01} and  \eqref{20261127eq02}, as well as the definition of the lower
endpoints of $\mathcal R_J$ and $\mathcal R_{J^{(i)}}$, we have
\begin{align*}
 \inf\mathcal R_{J^{(i)}}-\inf\mathcal R_J
 &\le\frac1n\sum_{k=0}^{n-1}
 \left(
 \sup_{E\in\mathbf{ALG}_{k+1}(J)}F_E
 -\sup_{E\in\mathbf{ALG}_k(J)}F_E
 \right)\\
 &=\frac1n\left(
       \sup_{E\in\mathbf{ALG}_n(J)}F_E-F_J
       \right)
 \le\frac{s_n(F)}n.
\end{align*}
Similarly, for the upper endpoints,
\begin{align*}
 \sup\mathcal R_{J^{(i)}}-\sup\mathcal R_J
 &\ge\frac1n\sum_{k=0}^{n-1}
 \left(
 \inf_{E\in\mathbf{ALG}_{k+1}(J)}F_E
 -\inf_{E\in\mathbf{ALG}_k(J)}F_E
 \right)\\
 &=\frac1n\left(
       \inf_{E\in\mathbf{ALG}_n(J)}F_E-F_J
       \right)
 \ge-\frac{s_n(F)}n.
\end{align*}
Since $r_J\in\mathcal R_J$, it follows that
\begin{equation}
 \inf\mathcal R_{J^{(i)}}\le r_J+\frac{s_n(F)}n,
 \qquad
 \sup\mathcal R_{J^{(i)}}\ge r_J-\frac{s_n(F)}n,
 \qquad i=1,2,3.
 \label{20261127eq04}
\end{equation}

We now choose the three values for $r_{J^{(1)}},r_{J^{(2)}},r_{J^{(3)}}$. Consider the continuous
nondecreasing function
$$
 x\longmapsto
 \sum_{i=1}^3
 \min\left\{\sup\mathcal R_{J^{(i)}},
       \max\left\{\inf\mathcal R_{J^{(i)}},x\right\}\right\}.
$$
For sufficiently small $x$, its value is
$\sum_{i=1}^3\inf\mathcal R_{J^{(i)}}$; for sufficiently
large $x$, its value is
$\sum_{i=1}^3\sup\mathcal R_{J^{(i)}}$.
Therefore, by \eqref{20261127eq03}, there exists $x\in\R$ at which
this function equals $3r_J$. For this choice of $x$, set
$$
 r_{J^{(i)}}:=
 \min\left\{\sup\mathcal R_{J^{(i)}},
       \max\left\{\inf\mathcal R_{J^{(i)}},x\right\}\right\},
 \qquad i=1,2,3.
$$
Then, we have 
\begin{equation} \label{20261127eq05}
 r_{J^{(i)}}\in\mathcal R_{J^{(i)}},
 \qquad \textrm{and} \qquad 
 \frac13\sum_{i=1}^3r_{J^{(i)}}=r_J.
\end{equation} 

It remains to estimate $|r_{J^{(i)}}-r_J|$. We consider two different cases. 

\vspace{0.1cm}

\noindent $\bullet$ \textit{Case I:} If $x\le r_J$, then by \eqref{20261127eq04},
$$
 r_{J^{(i)}}
 \le\max\{\inf\mathcal R_{J^{(i)}},x\} \le \max\left\{r_J+\frac{s_n(F)}n, x \right\}
 \le r_J+\frac{s_n(F)}n.
$$
On the other hand, by \eqref{20261127eq05}, we have 
$$
 r_{J^{(i)}}
 =3r_J-\sum_{\ell\ne i}r_{J^{(\ell)}}
 \ge3r_J-2\left(r_J+\frac{s_n(F)}n\right)
 =r_J-\frac{2s_n(F)}n.
$$

\vspace{0.1cm}

\noindent $\bullet$ \textit{Case II:} If $x\ge r_J$, by \eqref{20261127eq04} again, 
$$
 r_{J^{(i)}}
 \ge\min\{\sup\mathcal R_{J^{(i)}},x\} \ge \min\{r_J-\frac{s_n(F)}n, x\} 
 \ge r_J-\frac{s_n(F)}n.
$$
This together with \eqref{20261127eq05} gives
$$
 r_{J^{(i)}}
 =3r_J-\sum_{\ell\ne i}r_{J^{(\ell)}}
 \le3r_J-2\left(r_J-\frac{s_n(F)}n\right)
 =r_J+\frac{2s_n(F)}n.
$$
Thus, in both cases,
$$
 |r_{J^{(i)}}-r_J|\le\frac{2s_n(F)}n.
$$
This completes the induction.
\end{proof}

\subsection{Proof of Theorem~\ref{20261121thm01},
Part III: Construction of the bounded function}
\label{subsec:bounded-construction}

We now apply Lemma~\ref{20261126lem02} to complete the proof
of Lemma~\ref{20261125lem01}.

\begin{proof}[Proof of Lemma~\ref{20261125lem01}]
Fix a real-valued harmonic Bloch function $F$ and an integer
$n\ge1$. We need to construct a real function $u\in L^\infty(\T)$
such that
$$
 \|u\|_\infty\le s_n(F),
 \qquad
 \|F-P[u]\|_{\calB}\lesssim\frac{s_n(F)}n.
$$
The integer $n$ remains fixed throughout the proof.

\medskip
\noindent\textbf{Step 1. Construction of $u$.}
For each integer $N\ge1$, set
$$
 \alpha_{p,N}:=p3^{-N}, \qquad \textrm{with} \qquad
 \qquad p=0,\ldots,3^N-1.
$$
Apply Lemma~\ref{20261126lem02} to each grid
$\{\mathcal D_j^{\alpha_{p,N}}\}_{j\ge0}$, and write
$r_J^{\alpha_{p,N}}$ for the resulting numbers.
For $0\le j\le N$, define
$$
 \mathbf{r}_j^{\alpha_{p,N}}(\zeta):=
 \sum_{J\in\mathcal D_j^{\alpha_{p,N}}}
 r_J^{\alpha_{p,N}}\mathbf1_J(\zeta),
 \qquad \zeta\in\T.
$$
In particular, $\mathbf{r}_0^{\alpha_{p,N}}=F_\T$.
Since each $\alpha_{p,N}$ is an integer multiple of $3^{-N}$, one has
$$
 \mathcal D_N^{\alpha_{p,N}}=\mathcal D_N^0
 =\{[q3^{-N},(q+1)3^{-N}):q=0,\ldots,3^N-1\}.
$$

Define the real functions
$$
 \mathbf{v}_N:=\sum_{J\in\mathcal D_N^0}F_J\mathbf1_J,
 \qquad \textrm{and} \qquad
 \mathbf{u}_N:=3^{-N}\sum_{p=0}^{3^N-1}
       \bigl(\mathbf{v}_N-\mathbf{r}_N^{\alpha_{p,N}}\bigr).
$$
By \eqref{20261126eq02}, we have
$$
 \|\mathbf{v}_N-\mathbf{r}_N^{\alpha_{p,N}}\|_\infty
 =\max_{J\in\mathcal D_N^0}|F_J-r_J^{\alpha_{p,N}}|
 \le s_n(F).
$$
Consequently,
$$
 \|\mathbf{u}_N\|_\infty
 \le3^{-N}\sum_{p=0}^{3^N-1}
       \|\mathbf{v}_N-\mathbf{r}_N^{\alpha_{p,N}}\|_\infty
 \le s_n(F).
$$
By the Banach--Alaoglu theorem, we may pass to a subsequence, still denoted by
$\{\mathbf{u}_N\}$, and obtain a real-valued function $u\in L^\infty(\T)$
such that $\mathbf{u}_N\to u$ weak-star and
$\|u\|_\infty\le s_n(F)$.

\medskip
\noindent\textbf{Step 2. Estimate of $\|F-P[u]\|_{\calB}$.}
By \eqref{20261124eq01}, we have $P[\mathbf{v}_N]\to F$ locally
uniformly on $\D$. Along the subsequence chosen above,
we also have $P[\mathbf{u}_N]\to P[u]$ locally uniformly. Hence
\begin{equation}\label{20261127eq10}
 P[\mathbf{v}_N-\mathbf{u}_N]
 =P[\mathbf{v}_N]-P[\mathbf{u}_N]\longrightarrow F-P[u]
 \qquad\text{locally uniformly on }\D.
\end{equation}

For a harmonic function $H=A+\overline B$, with $A,B$ analytic,
write $H_z=A'$ and $H_{\bar z}=\overline{B'}$.
For every $0<r<1$, by the mean value property for harmonic functions, we have
$$
 \sup_{|z|\le r}
 \left|(P[\mathbf{v}_N-\mathbf{u}_N])_z(z)-(F-P[u])_z(z)\right|
 \lesssim_r
 \sup_{|z|\le(1+r)/2}
 \left|P[\mathbf{v}_N-\mathbf{u}_N](z)-(F-P[u])(z)\right|
 \longrightarrow0,
$$
and
$$
 \sup_{|z|\le r}
 \left|(P[\mathbf{v}_N-\mathbf{u}_N])_{\bar z}(z)
       -(F-P[u])_{\bar z}(z)\right|
 \lesssim_r
 \sup_{|z|\le(1+r)/2}
 \left|P[\mathbf{v}_N-\mathbf{u}_N](z)-(F-P[u])(z)\right|
 \longrightarrow0,
$$
as $N\to\infty$, where both limits follow from
\eqref{20261127eq10}.

It therefore suffices to prove that, for each fixed $a\in\D$
and all sufficiently large $N$,
\begin{equation}\label{20261129eq07}
 (1-|a|^2)
 \bigl(|(P[\mathbf{v}_N-\mathbf{u}_N])_z(a)|
       +|(P[\mathbf{v}_N-\mathbf{u}_N])_{\bar z}(a)|\bigr)
 \lesssim\frac{s_n(F)}n,
\end{equation}
with an implicit constant independent of $a$ and $N$.
Passing to the limit as $N\to\infty$ and then taking the
supremum over $a\in\D$ gives the desired estimate. To prove \eqref{20261129eq07}, note that $\mathbf{v}_N-\mathbf{u}_N$ is real valued, so $(P[\mathbf{v}_N-\mathbf{u}_N])_{\bar z}(a)=\overline{(P[\mathbf{v}_N-\mathbf{u}_N])_z(a)}$. Thus it remains to estimate $(P[\mathbf{v}_N-\mathbf{u}_N])_z(a)$.

\vspace{0.1cm}

For $a\in\D$, define
$$
 k_a(z):=\frac{(1-|a|^2)z}{(1-\bar a z)^2}.
$$
Note that
\begin{equation}\label{20261128eq03}
 |k_a(\zeta)|=\frac{1-|a|^2}{|\zeta-a|^2},
 \qquad \int_\T|k_a|\,dm=1,
 \qquad \int_\T k_a\,dm=0.
\end{equation}
Moreover, by \eqref{20261128eq01}, we have
\begin{equation}  \label{20261128eq02}
 (1-|a|^2)(P[v])_z(a)=\int_\T v\,\overline{k_a}\,dm,
 \qquad v\in L^\infty(\T).
\end{equation}
Now by the definition of $\mathbf{u}_N$ and the identity
$\mathbf{r}_0^{\alpha_{p,N}}=F_\T$, we have
\begin{align*}
 \mathbf{v}_N-\mathbf{u}_N
 =3^{-N}\sum_{p=0}^{3^N-1}\mathbf{r}_N^{\alpha_{p,N}}
 =F_\T+3^{-N}\sum_{p=0}^{3^N-1}\sum_{j=0}^{N-1}
       \bigl(\mathbf{r}_{j+1}^{\alpha_{p,N}}
             -\mathbf{r}_j^{\alpha_{p,N}}\bigr).
\end{align*}
Hence, by \eqref{20261128eq03} and \eqref{20261128eq02}, we have
\begin{align}
 (1-|a|^2)|(P[\mathbf{v}_N-\mathbf{u}_N])_z(a)|
 &=\left|3^{-N}\sum_{p=0}^{3^N-1}\sum_{j=0}^{N-1}
\int_\T \bigl(\mathbf{r}_{j+1}^{\alpha_{p,N}}
-\mathbf{r}_j^{\alpha_{p,N}}\bigr)
\overline{k_a}\,dm\right|\nonumber\\
&\le\sum_{j=0}^{N-1}3^{-N} \cdot \left(\sum_{p=0}^{3^N-1} \left|\int_\T
\bigl(\mathbf{r}_{j+1}^{\alpha_{p,N}}
-\mathbf{r}_j^{\alpha_{p,N}}\bigr)
\overline{k_a}\,dm\right| \right).
 \label{20261128eq04}
\end{align}

Since $a\in\D$ is fixed, we may take $N$ sufficiently large
that $1-|a|\ge3^{-N}$. We will use the following two estimates
\begin{equation}  \label{20261128eq05}
 \|\mathbf{r}_{j+1}^{\alpha_{p,N}}
-\mathbf{r}_j^{\alpha_{p,N}}\|_\infty
 \le\frac{2s_n(F)}n
 \qquad \textrm{and} \qquad 
 \int_J
 \bigl(\mathbf{r}_{j+1}^{\alpha_{p,N}}
-\mathbf{r}_j^{\alpha_{p,N}}\bigr)\,dm=0, \qquad J\in\mathcal D_j^{\alpha_{p,N}}.
\end{equation}
The first estimate follows from \eqref{20261126eq02}.
For the second, by
\eqref{20261126eq02}, we have
$$
 \int_J
 \bigl(\mathbf{r}_{j+1}^{\alpha_{p,N}}
       -\mathbf{r}_j^{\alpha_{p,N}}\bigr)\,dm
 =\frac{|J|}{3}\sum_{i=1}^3r_{J^{(i)}}^{\alpha_{p,N}}
       -|J|r_J^{\alpha_{p,N}}
 =0.
$$
We now estimate the terms in \eqref{20261128eq04}. Let us consider two 
different cases.

\medskip
\noindent $\bullet$ \textit{Case I: $3^{-j}\le1-|a|$.}
Fix $p$, and write each $J\in\mathcal D_j^{\alpha_{p,N}}$ as
$J=[b,b+3^{-j})$.
By the second identity in \eqref{20261128eq05}, we obtain
\begin{align} \label{20261129eq01a}
\left|\int_\T \bigl(\mathbf{r}_{j+1}^{\alpha_{p,N}}-\mathbf{r}_j^{\alpha_{p,N}}\bigr)
\overline{k_a}\,dm\right|
&=\left|\sum_{J\in\mathcal D_j^{\alpha_{p,N}}} \int_J
\bigl(\mathbf{r}_{j+1}^{\alpha_{p,N}}
-\mathbf{r}_j^{\alpha_{p,N}}\bigr)
\overline{\left(k_a(\zeta)-k_a(e^{2\pi ib}) \right)}\,dm(\zeta)\right| \nonumber \\
&\lesssim \frac{s_n(F)}n\sum_{J\in\mathcal D_j^{\alpha_{p,N}}} \int_b^{b+3^{-j}}
|k_a(e^{2\pi ix})-k_a(e^{2\pi ib})|\,dx \nonumber  \\
&\lesssim \frac{s_n(F)}n \sum_{J\in\mathcal D_j^{\alpha_{p,N}}} \int_b^{b+3^{-j}} \left(\int_b^x |k_a'(e^{2\pi iy})|dy \right)dx \nonumber \\
&\lesssim \frac{s_n(F)}n \cdot \sum_{J\in\mathcal D_j^{\alpha_{p,N}}} \int_b^{b+3^{-j}} \left(\int_J |k_a'|dm \right)dx \nonumber  \\
&\lesssim \frac{s_n(F)}n \cdot 3^{-j}\int_\T|k_a'|\,dm.
\end{align}
Since 
$$
k_a'(z)=\frac{(1-|a|^2)(1+\bar a z)}{(1-\bar a z)^3},
$$
we have
$$
 \int_\T|k_a'|\,dm
 \le\frac{2(1-|a|^2)}{1-|a|} \cdot \int_\T\frac{dm(\zeta)}{|1-\bar a\zeta|^2}
 =\frac2{1-|a|}.
$$
Plugging this estimate back to \eqref{20261129eq01a} and averaging over $p=0,\ldots,3^N-1$, we deduce that
\begin{equation}   \label{20261129eq01b}
 3^{-N}\sum_{p=0}^{3^N-1}
 \left|\int_\T
\bigl(\mathbf{r}_{j+1}^{\alpha_{p,N}}
-\mathbf{r}_j^{\alpha_{p,N}}\bigr)
\overline{k_a}\,dm\right|
 \lesssim\frac{s_n(F)}n \cdot \frac{3^{-j}}{1-|a|}.
\end{equation}

\medskip
\noindent $\bullet$ \textit{Case II: $3^{-j}>1-|a|$.}
In this case $a\ne0$.
Let $I$ be the arc centered at $a/|a|$ with
$|I|=\sqrt{3^{-j}(1-|a|)}$.
For each $p=0,\ldots,3^N-1$, we consider the following two cases.

\smallskip
\noindent\textsf{ \underline{(i) $I$ contains no endpoint of an arc in
$\mathcal D_{j+1}^{\alpha_{p,N}}$.}}
Then $I\subset J$ for some $J\in\mathcal D_{j+1}^{\alpha_{p,N}}$.
Since both $\mathbf{r}_{j+1}^{\alpha_{p,N}}$ and
$\mathbf{r}_j^{\alpha_{p,N}}$ are constant on $J$, we have
$$
 \mathbf{r}_{j+1}^{\alpha_{p,N}}
 -\mathbf{r}_j^{\alpha_{p,N}}=c
 \quad\text{on }I, \qquad \textrm{for some}
 \quad |c|\le\frac{2s_n(F)}n,
$$
where the bound for $c$ follows from \eqref{20261128eq05}.
By \eqref{20261128eq03}, we obtain
\begin{align} \label{20261129eq02}
\left|\int_\T \bigl(\mathbf{r}_{j+1}^{\alpha_{p,N}}
-\mathbf{r}_j^{\alpha_{p,N}}\bigr)
\overline{k_a}\,dm\right|
&=\left|\int_\T \bigl(\mathbf{r}_{j+1}^{\alpha_{p,N}}
-\mathbf{r}_j^{\alpha_{p,N}}-c\bigr)
\overline{k_a}\,dm\right| \nonumber \\
&=\left|\int_{\T\setminus I}
\bigl(\mathbf{r}_{j+1}^{\alpha_{p,N}}
-\mathbf{r}_j^{\alpha_{p,N}}-c\bigr)
\overline{k_a}\,dm\right|\nonumber  \\
&\lesssim  \frac{s_n(F)}n\int_{\T\setminus I}|k_a|\,dm.
\end{align}
To estimate the last integral, observe that, for $|x|\le1/2$,
$$
 \left|k_a \left(\frac{e^{2\pi ix}a}{|a|} \right) \right|
 =\frac{1-|a|^2}{(1-|a|)^2+4|a|\sin^2(\pi x)}
 \lesssim\frac{1-|a|}{(1-|a|)^2+x^2}, 
$$
where the implicit constant is independent of $a$. Since $I$ is centered at $a/|a|$, it follows that
$$
 \int_{\T\setminus I}|k_a|\,dm
 \lesssim(1-|a|)\int_{|I|/2}^{1/2}\frac{dx}{x^2}
 \lesssim\frac{1-|a|}{|I|}.
$$
Plugging the above estimate back to \eqref{20261129eq02}, we obtain
\begin{equation}  \label{20261129eq03}
 \left|\int_\T \bigl(\mathbf{r}_{j+1}^{\alpha_{p,N}}
-\mathbf{r}_j^{\alpha_{p,N}}\bigr)
\overline{k_a}\,dm\right|
 \lesssim\frac{s_n(F)}n \cdot \frac{1-|a|}{|I|}.
\end{equation}

\smallskip
\noindent \textsf{ \underline{(ii) $I$ contains at least one endpoint of an arc in
$\mathcal D_{j+1}^{\alpha_{p,N}}$.}}
In this case, by \eqref{20261128eq05} and
\eqref{20261128eq03}, we have
\begin{equation}  \label{20261129eq04}
 \left|\int_\T \bigl(\mathbf{r}_{j+1}^{\alpha_{p,N}}
-\mathbf{r}_j^{\alpha_{p,N}}\bigr)
\overline{k_a}\,dm\right|
 \le\frac{2s_n(F)}n\int_\T|k_a|\,dm
 =\frac{2s_n(F)}n.
\end{equation}
We next estimate the number of indices $p$ for which
$I$ contains such an endpoint.
The endpoints of the arcs in
$\mathcal D_{j+1}^{\alpha_{p,N}}$ are
$$
 \alpha_{p,N}+q3^{-(j+1)}\pmod1,
 \qquad q=0,\ldots,3^{j+1}-1.
$$
Since $j+1\le N$, for each fixed $q$, these points run through
$3^{-N}\Z/\Z$ exactly once as $p$ ranges from $0$ to $3^N-1$, and hence at most $3^N|I|+1$ of them lie in $I$.
Consequently,
\begin{align}  \label{20261129eq05}
3^{-N}\#\{p: I\cap(\alpha_{p,N}+3^{-(j+1)}\Z)\ne\varnothing\}
&\le3^{-N}\sum_{q=0}^{3^{j+1}-1}
\#\{p:\alpha_{p,N}+q3^{-(j+1)}\in I\}\nonumber\\
&\le3^{j+1}(|I|+3^{-N})  \nonumber \\
& \lesssim 3^j|I|,
\end{align}
where in the last inequality, we used
$|I|\ge1-|a|\ge3^{-N}$.

\smallskip
We now combine the estimates in (i) and (ii).
There are at most $3^N$ indices in (i), each satisfying
\eqref{20261129eq03}.
For the indices in (ii), we use \eqref{20261129eq04}
and \eqref{20261129eq05}.
Thus
\begin{align}  \label{20261129eq06}
3^{-N}\sum_{p=0}^{3^N-1} \left|\int_\T
\bigl(\mathbf{r}_{j+1}^{\alpha_{p,N}}
 -\mathbf{r}_j^{\alpha_{p,N}}\bigr)
\overline{k_a}\,dm\right|
&\lesssim\frac{s_n(F)}n
\left(\frac{1-|a|}{|I|}+3^j|I|\right)\nonumber\\
&=\frac{2s_n(F)}n\sqrt{3^j(1-|a|)}, 
\end{align}
where in the last identity, we used the fact that $|I|=\sqrt{3^{-j}(1-|a|)}$.

By \eqref{20261129eq01b} and \eqref{20261129eq06},
we may now sum over $j$ in \eqref{20261128eq04} to obtain
\begin{align*}
 (1-|a|^2)|(P[\mathbf{v}_N-\mathbf{u}_N])_z(a)|
 & \lesssim\frac{s_n(F)}n
 \left(
 \sum_{\substack{0\le j<N\\3^{-j}\le1-|a|}}
       \frac{3^{-j}}{1-|a|}
 +\sum_{\substack{0\le j<N\\3^{-j}>1-|a|}}
       \sqrt{3^j(1-|a|)}
 \right) \\
 &\lesssim\frac{s_n(F)}n.
\end{align*}
This proves \eqref{20261129eq07}, and hence 
$$
 \|F-P[u]\|_{\calB}\lesssim\frac{s_n(F)}n.
$$
The proof is complete. 
\end{proof}

\bigskip 

\section{Proof of Theorem~\ref{thm:main}}\label{sec03}

\subsection{From harmonic to analytic approximation}

Fix $f\in\calB$ and $u\in L^\infty(\T)$, and let $A,B$ be
the analytic functions defined in \eqref{20261129eq20}. Then
$$
 P[u]=A+\overline B,
 \qquad \textrm{and} \qquad
 f-P[u]=(f-A)+\overline{(-B)}.
$$
Motivated by the discussion following \eqref{20261129eq01}, we first aim to prove the following estimate
\begin{equation} \label{20261129eq030}
 \dist_{\calB}(f,H^\infty)
 \lesssim\|f-P[u]\|_{\calB},
\end{equation}
with an implicit constant independent of $f$ and $u$.

Observe that by \eqref{20261123eq01}, we have
$$
 \max\{\|f-A\|_{\calB},\|B\|_{\calB}\}
 \le\|f-P[u]\|_{\calB}.
$$
Consequently,
\begin{align*}
 \dist_{\calB}(f,H^\infty)
 &\le\|f-A\|_{\calB}+\dist_{\calB}(A,H^\infty)\\
 &\le\|f-P[u]\|_{\calB}+\dist_{\calB}(A,H^\infty).
\end{align*}
Since $\|B\|_{\calB}\le\|f-P[u]\|_{\calB}$, to prove
\eqref{20261129eq030}, it suffices to establish $\dist_{\calB}(A,H^\infty)\lesssim\|B\|_{\calB}$.

We prove this estimate in the following proposition.

\begin{prop}\label{20261129prop01}
Let $A,B$ be analytic on $\D$, and suppose that
$M:=\|A+\overline B\|_\infty<\infty$. Then
$$
 \dist_{\calB}(A,H^\infty)\lesssim\|B\|_{\calB}.
$$
More precisely, for every $\eps>0$, there exists $h\in H^\infty$
such that
$$
 \|A-h\|_{\calB}\lesssim\|B\|_{\calB}+\eps
 \qquad \textrm{and} \qquad 
 \|h\|_\infty\lesssim M+\frac{M^2}{\eps}.
$$
\end{prop}

We first prove an integral estimate needed in the proof of
Proposition~\ref{20261129prop01}. Recall the
Green's formula, with normalized area measure:
\begin{equation}  \label{20261130eq22}
 2\int_\D v_{z\bar z}(z)\log\frac1{|z|}\,dA(z)
 =\int_\T v\,dm-v(0),
\end{equation}
where $v$ is twice continuously differentiable in a neighborhood
of $\overline\D$.

\begin{lem}\label{lem:pairing}
Suppose that $A,B,p,q$ are analytic in a neighborhood of
$\overline\D$, and put $M=\|A+\overline B\|_\infty$. Then
\begin{equation}  \label{20261130eq20}
 \int_\D |B'|\,\bigl||p'|-|q'|\bigr|
\log\frac1{|z|}\,dA(z)
 \lesssim M\|p+\overline q\|_{L^1}^{1/2}
\bigl(\|p\|_{L^1}+\|q\|_{L^1}\bigr)^{1/2}.
\end{equation}
\end{lem}

\begin{proof}
If $M=0$, then $B'=0$ and the assertion follows.
Suppose that $M>0$, and fix $\delta>0$.
By Cauchy--Schwarz, we have
\begin{equation}\label{20261130eq01}
 \int_\D |B'|\,\bigl||p'|-|q'|\bigr|
                  \log\frac1{|z|}\,dA(z)
 \le\calM_1^{1/2}\calM_2^{1/2},
\end{equation}
where
$$
 \calM_1:=
 \int_\D |B'|^2\sqrt{|p+\overline q|^2+\delta^2}
                  \log\frac1{|z|}\,dA(z)
$$
and
$$
 \calM_2:=
 \int_\D
 \frac{(|p'|-|q'|)^2}{\sqrt{|p+\overline q|^2+\delta^2}}
                  \log\frac1{|z|}\,dA(z).
$$

\medskip
\noindent\textit{Estimate of $\calM_1$.}
Since
$$
 \sqrt{|p+\overline q|^2+\delta^2} \le\sqrt{|p|^2+\delta^2}+\sqrt{|q|^2+\delta^2},
$$
this gives
\begin{equation}\label{20261130eq23}
 \calM_1
 \le\int_\D |B'|^2
       \left(\sqrt{|p|^2+\delta^2}+\sqrt{|q|^2+\delta^2}\right)
                  \log\frac1{|z|}\,dA(z).
\end{equation}
We first estimate the term involving $p$. Since
$$
\left(\log\sqrt{|p|^2+\delta^2}\right)_{z\bar z}
 =\frac{\delta^2|p'|^2}{2(|p|^2+\delta^2)^2}\ge0 \qquad \textrm{and} \qquad 
 \bigl(|A+\overline B|^2\bigr)_{z\bar z}
 =|A'|^2+|B'|^2,
$$
we have 
\begin{align}  \label{20261130eq21}
 \left(e^{\frac{|A+\overline B|^2}{M^2}}\sqrt{|p|^2+\delta^2}
 \right)_{z\bar z}
 &\ge e^{\frac{|A+\overline B|^2}{M^2}} \cdot \sqrt{|p|^2+\delta^2} \cdot \frac{|A'|^2+|B'|^2}{M^2}\nonumber\\
 &\ge\frac{|B'|^2}{M^2}\sqrt{|p|^2+\delta^2}.
\end{align}
Hence, by \eqref{20261130eq21} and \eqref{20261130eq22},
using $|A+\overline B|\le M$, we obtain
\begin{align*}
 \int_\D |B'|^2\sqrt{|p|^2+\delta^2}
                  \log\frac1{|z|}\,dA(z)
 &\lesssim M^2 \cdot \int_\T
       e^{\frac{|A+\overline B|^2}{M^2}}
       \sqrt{|p|^2+\delta^2}\,dm\\
 &\lesssim M^2 \bigl(\|p\|_{L^1}+\delta\bigr).
\end{align*}
Applying the same estimate with $q$ in place of $p$ and
substituting both bounds into \eqref{20261130eq23},
we obtain
\begin{equation}\label{20261130eq24}
 \calM_1 
 \lesssim M^2\bigl(\|p\|_{L^1}+\|q\|_{L^1}+\delta\bigr).
\end{equation}

\medskip
\noindent\textbf{Estimate of $\calM_2$.}
In this case, note that 
\begin{align}  \label{20261130eq25}
4\sqrt{|p+\overline q|^2+\delta^2}
       \left(\sqrt{|p+\overline q|^2+\delta^2}\right)_{z\bar z} 
 &=2(|p'|^2+|q'|^2)-\frac{
   |p'\overline{(p+\overline q)}+q'(p+\overline q)|^2
 }{|p+\overline q|^2+\delta^2}\nonumber\\
 &\ge 2(|p'|^2+|q'|^2)-(|p'|+|q'|)^2
\frac{|p+\overline q|^2}{|p+\overline q|^2+\delta^2} \nonumber\\
 &\ge 2(|p'|^2+|q'|^2)-(|p'|+|q'|)^2
 =(|p'|-|q'|)^2.
\end{align}
Thus, by \eqref{20261130eq25} and \eqref{20261130eq22},
we see that 
\begin{align}
 \calM_2 
 &\lesssim \int_\D \left(\sqrt{|p+\overline q|^2+\delta^2}\right)_{z\bar z}
\log\frac1{|z|}\,dA(z) \nonumber \\ 
 &\lesssim \int_\T\sqrt{|p+\overline q|^2+\delta^2}\,dm\nonumber\\
 &\lesssim \bigl(\|p+\overline q\|_{L^1}+\delta\bigr).
 \label{20261201eq01}
\end{align}

\medskip
Substituting \eqref{20261130eq24} and
\eqref{20261201eq01} into \eqref{20261130eq01},
we conclude that
\begin{align*}
 \int_\D |B'|\,\bigl||p'|-|q'|\bigr| \log\frac1{|z|}\,dA(z)
 &\le\calM_1^{1/2}\calM_2^{1/2}\\
 &\lesssim
M\bigl(\|p\|_{L^1}+\|q\|_{L^1}+\delta\bigr)^{1/2}
  \bigl(\|p+\overline q\|_{L^1}+\delta\bigr)^{1/2}.
\end{align*}
Letting $\delta\to0^+$ proves \eqref{20261130eq20}.
\end{proof}

\begin{proof}[Proof of Proposition~\ref{20261129prop01}]
If $M=0$, then $A$ and $B$ are constant, and we may take $h=0$.
Suppose that $M>0$, and fix $\eps>0$.
We first assume that $A,B$ are analytic in a neighborhood of
$\overline\D$.

For arbitrary points $a_1,\ldots,a_m\in\D$, we will construct
$h\in H^\infty$ such that
\begin{equation} \label{20261130eq26}
\begin{cases}
 \|h\|_\infty
 \lesssim M+\frac{M^2}{\eps},\\
 \\
 \max\limits_{1\le j\le m}(1-|a_j|^2)|(A-h)'(a_j)|
 \lesssim\|B\|_{\calB}+\eps, 
\end{cases}
\end{equation}
where the implicit constants in above estimates will be independent of $m$ and the points $a_1,\ldots,a_m$.

\medskip
\noindent\textbf{Step 1. Reduction to a dual estimate.}
Recall that
$$
 k_a(z)=\frac{(1-|a|^2)z}{(1-\bar a z)^2},
 \qquad a,z\in\D.
$$
For $c_1,\ldots,c_m\in\C$, put
\begin{equation} \label{20261130eq30}
 q=\sum_{j=1}^m c_jk_{a_j}.
\end{equation} 
By \eqref{20261128eq03}, we have
\begin{equation} \label{20261201eq03a}
 q(0)=0,
 \qquad \textrm{and} \qquad 
 \|q\|_{L^1}\le\sum_{j=1}^m|c_j|.
\end{equation} 
To obtain \eqref{20261130eq26}, it suffices to
prove that, for every analytic polynomial $p$ with $p(0)=0$,
\begin{equation}
 \left|\int_\T A\overline q\,dm\right|
 \lesssim
 \left(M+\frac{M^2}{\eps}\right)\|p+\overline q\|_{L^1}
 +(\|B\|_{\calB}+\eps)\sum_{j=1}^m|c_j|.
 \label{20261130eq28}
\end{equation}

Temporarily assuming \eqref{20261130eq28}, we prove \eqref{20261130eq26}. Consider the subspace of $L^1(\T)\times\C^m$ consisting of
the vectors
$$
 (p+\overline q,\overline c_1,\ldots,\overline c_m)
 \qquad \textrm{with}  \qquad  
 q=\sum_{j=1}^m c_jk_{a_j},
$$
where $p$ is an analytic polynomial with $p(0)=0$.
On this subspace, define the complex-linear functional
$$
 \Lambda(p+\overline q,\overline c_1,\ldots,\overline c_m)
 :=\int_\T A\overline q\,dm.
$$
Moreover, equip $L^1(\T)\times\C^m$ with the norm
$$
 \|(w,\xi_1,\ldots,\xi_m)\|_{L^1(\T) \times \C^m}
 :=\left(M+\frac{M^2}{\eps}\right)\|w\|_{L^1}
 +(\|B\|_{\calB}+\eps)\sum_{j=1}^m|\xi_j|.
$$
By \eqref{20261130eq28}, the norm of $\Lambda$ is bounded by
an absolute constant. By the Hahn--Banach theorem,  $\Lambda$ extends to a bounded complex-linear functional on $L^1(\T)\times\C^m$ with the same bound.
Since $(L^1(\T))^*=L^\infty(\T)$, there are
$v\in L^\infty(\T)$ and $e_1,\ldots,e_m\in\C$ such that
\begin{equation}  \label{20261130eq27}
 \int_\T A\overline q\,dm
 =\int_\T v(p+\overline q)\,dm
 +\sum_{j=1}^m e_j\overline c_j,
\end{equation}
with
$$
 \|v\|_\infty\lesssim M+\frac{M^2}{\eps}
 \qquad \textrm{and} \qquad 
 \max_{1\le j\le m}|e_j|\lesssim\|B\|_{\calB}+\eps.
$$

We claim that $h:=P[v]$ satisfies
\eqref{20261130eq26}.
First, taking $c_1=\cdots=c_m=0$ and $p(\zeta)=\zeta^k$ in
\eqref{20261130eq27}, we obtain
$$
 \int_\T v(\zeta)\zeta^k\,dm(\zeta)=0,
 \qquad k\ge1.
$$
Thus the negative Fourier coefficients of $v$ vanish, and
$$
 h(z)=P[v](z)
 =\sum_{k=0}^\infty
 \left(\int_\T v(\zeta)\overline\zeta^{\,k}\,dm(\zeta)\right)z^k.
$$
In particular, $h$ is analytic on $\D$, and
$$
 \|h\|_\infty\le\|v\|_\infty
 \lesssim M+\frac{M^2}{\eps}.
$$
This gives the first estimate in  \eqref{20261130eq26}. 

Next, fix $1\le j\le m$. Taking $p=0$, $c_j=1$, and
$c_\ell=0$ for $\ell\ne j$ in \eqref{20261130eq27},
we obtain
$$
 \int_\T(A-v)\overline{k_{a_j}}\,dm=e_j.
$$
Since $P[A]=A$ and $h=P[v]$, by \eqref{20261128eq02}, we have
\begin{align*}
 (1-|a_j|^2)|(A-h)'(a_j)|
 &=(1-|a_j|^2) \left| \left(P[A-v] \right)_z(a_j) \right|  \\ 
 &=\left|\int_\T(A-v)\overline{k_{a_j}}\,dm\right| \\
 &=|e_j|\lesssim\|B\|_{\calB}+\eps.
\end{align*}
This proves the second estimate in \eqref{20261130eq26}. 

\medskip
\noindent\textbf{Step 2. Proof of \eqref{20261130eq28}.}
Since $p(0)=q(0)=0$, we have
$$
 \int_\T Ap\,dm=0
 \qquad \textrm{and} \qquad 
 \int_\T\overline{Bq}\,dm=0.
$$
Using the above identities and then applying \eqref{20261130eq22} to $\overline Bp$, we see that 
\begin{align*}
 \int_\T A\overline q\,dm
 &=\int_\T(A+\overline B)(p+\overline q)\,dm
 -\int_\T\overline Bp\,dm\nonumber\\
 &=\int_\T(A+\overline B)(p+\overline q)\,dm
-2\int_\D\overline{B'}p'\log\frac1{|z|}\,dA(z).
\end{align*}
Combining the above estimate with the facts that $|A+\overline B|\le M$ and
$|p'|\le|q'|+\bigl||p'|-|q'|\bigr|$, we deduce that 
\begin{equation}  \label{20261130eq29}
 \left|\int_\T A\overline q\,dm\right|
 \le M\|p+\overline q\|_{L^1}+2\calL_1+2\calL_2
\end{equation} 
where
$$
\calL_1:=\int_\D|B'q'|\log\frac1{|z|}\,dA(z)
$$
and
$$
\calL_2:=\int_\D|B'|\,\bigl||p'|-|q'|\bigr|
 \log\frac1{|z|}\,dA(z).
$$

\medskip
\noindent\textit{Estimate of $\calL_1$.}
Passing to polar coordinates and using \eqref{20261130eq30}, 
\begin{align}  \label{20261130eq40}
 \calL_1
 &\le\|B\|_{\calB} \cdot \int_0^1
 \frac{2r\log(1/r)}{1-r^2}  \left(\int_\T|q'(r\zeta)|\,dm(\zeta) \right) dr\nonumber\\
 &\le\|B\|_{\calB} \cdot \sum_{j=1}^m|c_j|
\left(\int_0^1\int_\T|k_{a_j}'(r\zeta)|\,dm(\zeta)\,dr \right),
\end{align}
where in the above estimate, we used the elementary estimate $2r\log(1/r)\le1-r^2$.
To estimate the last integral, note that
$$
 k_a'(z)=\frac{(1-|a|^2)(1+\bar a z)}{(1-\bar a z)^3}.
$$
Consequently, for $0\le r<1$, we have
\begin{align*}
 \int_\T|k_a'(r\zeta)|\,dm(\zeta)
 &\le\frac{(1-|a|^2)(1+r|a|)}{1-r|a|} \cdot
 \int_\T\frac{dm(\zeta)}{|1-r\bar a\zeta|^2}\\
 &=\frac{(1-|a|^2)(1+r|a|)}
 {(1-r|a|)(1-r^2|a|^2)}
 =\frac{1-|a|^2}{(1-r|a|)^2}.
\end{align*}
Integrating in $r$, we obtain
\begin{equation}  \label{20261201eq02}
\int_0^1\int_\T|k_a'(r\zeta)|\,dm(\zeta)\,dr
 \le  (1-|a|^2) \int_0^1\frac{dr}{(1-r|a|)^2} \lesssim 1. 
\end{equation}
Substituting \eqref{20261201eq02} into
\eqref{20261130eq40}, we obtain
\begin{equation} \label{20261201eq03}
 \int_\D|B'q'|\log\frac1{|z|}\,dA(z)
 \lesssim \|B\|_{\calB} \cdot \sum_{j=1}^m|c_j|.
\end{equation}

\medskip
\noindent\textit{Estimate of $\calL_2$.}
By the triangle inequality and \eqref{20261201eq03a}, 
we have
$$
 \|p\|_{L^1}+\|q\|_{L^1}
 \le\|p+\overline q\|_{L^1}+2\|q\|_{L^1}
 \le\|p+\overline q\|_{L^1}+2\sum_{j=1}^m|c_j|.
$$
Applying \eqref{20261130eq20} and then Young's inequality,
we obtain
\begin{align}
\int_\D|B'|\,\bigl||p'|-|q'|\bigr|
 \log\frac1{|z|}\,dA(z)
 &\lesssim
 M\|p+\overline q\|_{L^1}^{1/2} \bigl(\|p\|_{L^1}+\|q\|_{L^1}\bigr)^{1/2}\nonumber\\
 & \le
 M\|p+\overline q\|_{L^1}^{1/2}
 \left(\|p+\overline q\|_{L^1}
 +2\sum_{j=1}^m|c_j|\right)^{1/2}\nonumber\\
 &\quad\le
 M\|p+\overline q\|_{L^1}
 +\sqrt2 M\|p+\overline q\|_{L^1}^{1/2}
 \left(\sum_{j=1}^m|c_j|\right)^{1/2}\nonumber\\
 &\quad\lesssim
 \left(M+\frac{M^2}{\eps}\right)\|p+\overline q\|_{L^1}
 +\eps\sum_{j=1}^m|c_j|.
 \label{20261201eq10}
\end{align}
Substituting \eqref{20261201eq03} and
\eqref{20261201eq10} into \eqref{20261130eq29}
proves \eqref{20261130eq28}. This finishes the proof of \eqref{20261130eq26} when assuming $A, B$ are analytic in a neighborhood of $\overline{\D}$. 

\medskip
\noindent\textbf{Step 3. Passage to the limit.}
We now consider general $A,B$ analytic on $\D$.
Choose a dense sequence $\{a_j\}_{j\ge1}$ in $\D$ and a sequence
$0<\rho_m<1$ with $\rho_m\to1$, and put
$$
 A_m(z):=A(\rho_m z)
 \qquad \textrm{and} \qquad 
 B_m(z):=B(\rho_m z).
$$
Then $A_m,B_m$ are analytic in a neighborhood of $\overline\D$,
and
$$
 \|A_m+\overline{B_m}\|_\infty\le M.
$$
Moreover,
$$
 (1-|z|^2)|B_m'(z)|
 \le\frac{\rho_m(1-|z|^2)}{1-\rho_m^2|z|^2}\|B\|_{\calB}
 \le\|B\|_{\calB},
$$
so $\|B_m\|_{\calB}\le\|B\|_{\calB}$.
Applying {\bf Steps~1} and {\bf 2} to $A_m,B_m$ at
$a_1,\ldots,a_m$, we obtain $h_m\in H^\infty$ such that
$$
\begin{cases}
 \|h_m\|_\infty
 \lesssim M+\frac{M^2}{\eps},\\
 \\
 \max\limits_{1\le j\le m}(1-|a_j|^2)|(A_m-h_m)'(a_j)| 
 \lesssim\|B\|_{\calB}+\eps.
\end{cases}
$$
By Montel's theorem and Cauchy's integral formula, passing to a subsequence
if necessary,
we obtain $h\in H^\infty$ such that
$$
 h_m\longrightarrow h,
 \qquad h_m'\longrightarrow h'
 \qquad\text{locally uniformly on }\D,
$$
and $\|h\|_\infty\lesssim M+M^2/\eps$.
Since $A_m'\to A'$ locally uniformly, for each fixed $j$, one has
$$
 (1-|a_j|^2)|(A-h)'(a_j)|
 =\lim_{m\to\infty}(1-|a_j|^2)|(A_m-h_m)'(a_j)|
 \lesssim\|B\|_{\calB}+\eps.
$$
Since the sequence $\{a_j\}_{j \ge 1}$ is dense in $\D$, by continuity,
$$
 \|A-h\|_{\calB}
 =\sup_{j\ge1}(1-|a_j|^2)|(A-h)'(a_j)|
 \lesssim\|B\|_{\calB}+\eps.
$$
Finally,
$$
 \dist_{\calB}(A,H^\infty)
 \le\|A-h\|_{\calB}
 \lesssim\|B\|_{\calB}+\eps.
$$
Letting $\eps\to0^+$ completes the proof of Proposition \ref{20261129prop01}. 
\end{proof}

\subsection{Completion of the proof}

\begin{proof}[Proof of Theorem~\ref{thm:main}.]
Fix $f\in\calB$. By \eqref{20261124eq24}, we have
$$
 \lim_{n\to\infty}\frac{s_n(f)}n
 =\inf_{k\ge1}\frac{s_k(f)}k.
$$
Thus, to prove \eqref{eq:dist}, it remains to compare this limit
with $\dist_{\calB}(f,H^\infty)$.

We first establish
\begin{equation}
 \dist_{\calB}(f,H^\infty)
 \simeq\inf_{u\in L^\infty(\T)}\|f-P[u]\|_{\calB}.
 \label{20261122eq01-analytic}
\end{equation}
For every $h\in H^\infty$, we have $h=P[h^*]$ with
$h^*\in L^\infty(\T)$. Therefore,
$$
 \inf_{u\in L^\infty(\T)}\|f-P[u]\|_{\calB}
 \le\inf_{h\in H^\infty}\|f-h\|_{\calB}
 =\dist_{\calB}(f,H^\infty).
$$
On the other hand side, fix $u\in L^\infty(\T)$ and let
$A,B$ be the analytic functions defined in \eqref{20261129eq20}.
Then since $f-P[u]=(f-A)+\overline{(-B)}$, by
\eqref{20261123eq01}, we have
$$
 \|f-A\|_{\calB}+\|B\|_{\calB}
 \le2\|f-P[u]\|_{\calB}.
$$
Consequently, by Proposition~\ref{20261129prop01}, we obtain
\begin{align*}
 \dist_{\calB}(f,H^\infty)
 &\le\|f-A\|_{\calB}+\dist_{\calB}(A,H^\infty)\\
 &\lesssim\|f-A\|_{\calB}+\|B\|_{\calB}\\
 &\lesssim\|f-P[u]\|_{\calB}.
\end{align*}
This proves \eqref{20261129eq030}.
Taking the infimum over $u\in L^\infty(\T)$ completes the
proof of \eqref{20261122eq01-analytic}.

\medskip
In view of \eqref{20261122eq01-analytic}, it remains to prove
\begin{equation} \label{20261201eq40}
 \lim_{n\to\infty}\frac{s_n(f)}n
 \simeq\inf_{u\in L^\infty(\T)}\|f-P[u]\|_{\calB}.
\end{equation}
For each fixed $u\in L^\infty(\T)$, dividing
\eqref{20261122eq01} by $n$, we obtain
$$
 \frac{s_n(f)}n
 \lesssim\frac{\|u\|_\infty}{n}+\|f-P[u]\|_{\calB}.
$$
Letting $n\to\infty$ first and then taking the infimum over $u$,
we have
\begin{equation}
 \lim_{n\to\infty}\frac{s_n(f)}n
 \lesssim\inf_{u\in L^\infty(\T)}\|f-P[u]\|_{\calB}.
 \label{20261201eq42}
\end{equation}
Conversely, for every $n\ge1$, by \eqref{20261122eq01}, we obtain
$$
 \inf_{u\in L^\infty(\T)}\|f-P[u]\|_{\calB} \le\inf_{u\in L^\infty(\T)}
 \left(\frac{\|u\|_\infty}{n}+\|f-P[u]\|_{\calB}\right) \lesssim\frac{s_n(f)}n.
$$
Letting $n \to \infty$ in the above estimate and combining this with \eqref{20261201eq42} yields \eqref{20261201eq40}. The proof is complete. 
\end{proof}

\bigskip 

\section{A variant of Garnett and Jones's characterization of
$\overline{H^\infty}^{\,\mathrm{BMOA}}$}
\label{sec04}

Recall that 
$$
T_n(u)=\sup_{I\subseteq\T}
\sup_{\substack{E\subset I\ {\rm measurable}\\
|E|=3^{-n}|I|}}|u_E-u_I|,
$$
and our goal is to show that for any $f \in \textrm{BMOA}$,  
$$
 \dist_{\mathrm{BMOA}}(f,H^\infty)
\simeq\lim_{n\to\infty}\frac{T_n(f^*)}n
$$
where $f^*$ is the radial limit of $f \in H^1$.

\subsection{Proof of Theorem~\ref{20261122thm02}}

We first show that
$T_n(u)/n$ has a limit. As in the case of $s_n(f)$, this follows
from subadditivity.

\begin{lem}\label{lem:unrestricted}
Let $u\in\mathrm{BMO}(\T)$. For all
integers $n,m\ge1$, we have
$$
 T_{n+m}(u)\le T_n(u)+T_m(u).
$$
\end{lem}

\begin{proof}
Fix an arc $I$ and a measurable set $E\subset I$ with
$|E|=3^{-(n+m)}|I|$. We shall prove
$$
|u_E-u_I|\le T_n(u)+T_m(u).
$$
Since $|E|/|I|=3^{-(n+m)}<3^{-m}$, by the one-dimensional
rising sun lemma, applied to $\mathbf1_E$ on $I$ at height
$3^{-m}$, we see that there exists a finite or countable family of subarcs
$J\subset I$ with disjoint interiors such that
$$
 |E\cap J|=3^{-m}|J| \qquad \textrm{and} 
 \qquad
 \mathbf1_E\le3^{-m}
 \quad\text{a.e. on }I\setminus\bigcup_J J;
$$
see~\cite{KLS}. Set $S=\bigcup_J J$. Since $3^{-m}<1$, we
have $E\subset S$ up to a null set. Consequently, we have 
$$
 |S|=\sum_J|J|
 =3^m\sum_J|E\cap J|
 =3^m|E|=3^{-n}|I|
 \qquad \textrm{and} \qquad 
 \frac{|E\cap J|}{|E|}=\frac{|J|}{|S|}.
$$
These identities therefore give
\begin{align*}
 |u_E-u_I|
 &\le |u_S-u_I|+|u_E-u_S|\\
 &=|u_S-u_I|
   +\left|\sum_J\frac{|J|}{|S|}
                    (u_{E\cap J}-u_J)\right|\\
 &\le T_n(u)+\sum_J\frac{|J|}{|S|}T_m(u)\\
 &=T_n(u)+T_m(u).
\end{align*}
Taking the supremum over $I$ and $E$ proves the desired lemma.
\end{proof}

\begin{proof}[Proof of Theorem~\ref{20261122thm02}]
Observe first that by the definition of $T_n$, we have
$$
 T_n(u)\le3^n\|u\|_{\mathrm{BMO}}<\infty.
$$
Fix $k\ge1$. For $n>k$, write $n=qk+r$, where $1\le r\le k$.
By Lemma~\ref{lem:unrestricted}, we obtain
$$
 T_n(u)\le qT_k(u)+T_r(u)
 \le qT_k(u)+\max_{1\le j\le k}T_j(u).
$$
Dividing by $n$ on both sides of the above estimate and then letting $n\to\infty$, we deduce that
$$
 \limsup_{n\to\infty}\frac{T_n(u)}n\le\frac{T_k(u)}k.
$$
Since $k$ is arbitrary, it follows that
$$
 \limsup_{n\to\infty}\frac{T_n(u)}n
 \le\inf_{k\ge1}\frac{T_k(u)}k
 \le\liminf_{n\to\infty}\frac{T_n(u)}n.
$$
Thus
\begin{equation}\label{20261201eq45}
 \lim_{n\to\infty}\frac{T_n(u)}n
 =\inf_{k\ge1}\frac{T_k(u)}k.
\end{equation}
We now compute the limit in \eqref{20261201eq45}. 

\medskip
\noindent\textbf{Step 1. The upper bound.}
Fix $\eps>\eps(u)$, where we recall that $\eps(u)$ is the infimum in the John--Nirenberg estimate \eqref{20261122eq11} associated to $u$. Therefore, there exists
$C_\eps\ge1$ such that
$$
 |\{\zeta\in I:|u(\zeta)-u_I|>\lambda\}|
 \le C_\eps e^{-\lambda/\eps}|I|
$$
for every arc $I$ and every $\lambda>0$.
For any measurable $E\subset I$ with $|E|=3^{-n}|I|$, we have
\begin{align*}
 |u_E-u_I|
 &\le\frac1{|E|}\int_E|u-u_I|\,dm\\
 &=\frac1{|E|}\int_0^\infty
       |\{\zeta\in E:|u(\zeta)-u_I|>\lambda\}|\,d\lambda\\
 &\le\int_0^\infty
       \min\{1,C_\eps3^n e^{-\lambda/\eps}\}\,d\lambda\\
 &=\int_0^{\eps\log(C_\eps3^n)}d\lambda
+C_\eps3^n\int_{\eps\log(C_\eps3^n)}^\infty e^{-\lambda/\eps}\,d\lambda\\
 &=\eps\bigl(n\log3+\log C_\eps+1\bigr).
\end{align*}
Taking the supremum over $I$ and $E$, one has
$$
 \frac{T_n(u)}n
 \le\eps\log3+\frac{\eps(\log C_\eps+1)}n.
$$
Letting $n\to\infty$ and then $\eps\to \eps(u)$ proves
\begin{equation}\label{20261202eq01}
\lim_{n\to\infty}\frac{T_n(u)}n\le(\log3)\eps(u).
\end{equation}

\medskip
\noindent\textbf{Step 2. The lower bound.}
Next, we shall prove that
$$
 \eps(u)\le\frac1{\log3}
 \lim_{n\to\infty}\frac{T_n(u)}n.
$$
To recover \eqref{20261122eq11}
from the definition of $T_n$, first observe that, for every
$\eta\in\T$ and every $n\ge1$,
\begin{equation}\label{20261202eq02}
 \bigl|\{\zeta\in I:
       \operatorname{Re}(\overline\eta(u(\zeta)-u_I))
                         >T_n(u)\}\bigr|
 \le3^{-n}|I|.
\end{equation}
Indeed, if the set on the left had measure greater than
$3^{-n}|I|$, we could choose a measurable subset $E$ of that
set with $|E|=3^{-n}|I|$. We would then have
$$
 T_n(u)
 <\frac1{|E|}\int_E
       \operatorname{Re}(\overline\eta(u-u_I))\,dm
 =\operatorname{Re}(\overline\eta(u_E-u_I))
 \le|u_E-u_I|
 \le T_n(u),
$$
which is a contradiction.

\vspace{0.1cm}

Fix
$$
 a>\lim_{n\to\infty}\frac{T_n(u)}n,
 \qquad 0<c<1.
$$
Choose an integer $N\ge3$ such that $\cos(\pi/N)\ge c$, and
set $\eta_j=e^{2\pi ij/N}$, $1\le j\le N$. Then
$$
 \max_{1\le j\le N}\operatorname{Re}(\overline{\eta_j}w)
 \ge\cos(\pi/N)|w|
 \ge c|w|,
 \qquad w\in\C.
$$
For all sufficiently large $n$, we have $T_n(u)\le an$.
Hence, if $\lambda$ is sufficiently large and
$n=\lfloor c\lambda/a\rfloor$, then
$$
 T_n(u)\le an\le c\lambda
$$
and
$$
 \{\zeta\in I:|u(\zeta)-u_I|>\lambda\}
 \subseteq
 \bigcup_{j=1}^N
 \{\zeta\in I:
   \operatorname{Re}(\overline{\eta_j}(u(\zeta)-u_I))
                     >T_n(u)\}.
$$
By \eqref{20261202eq02}, we therefore obtain
\begin{align*}
 \frac{|\{\zeta\in I:|u(\zeta)-u_I|>\lambda\}|}{|I|}
 \le N3^{-n}
 =N3^{-\lfloor c\lambda/a\rfloor}
 \le3N e^{-(c\log3)\lambda/a}.
\end{align*}
Combining this with the trivial bound
$|\{\zeta\in I:|u(\zeta)-u_I|>\lambda\}|\le |I|$, we obtain
$$
 \frac{|\{\zeta\in I:|u(\zeta)-u_I|>\lambda\}|}{|I|}
 \le C_{u,a,c} e^{-(c\log3)\lambda/a},
 \qquad \lambda>0, 
$$
where the constant $C_{u,a,c}$ is independent of $I$ and $\lambda$. Therefore, by the definition of $\eps(u)$, we conclude that
$$
 \eps(u)\le\frac{a}{c\log3}.
$$
Letting $a$ decrease to $\lim_{n\to\infty}T_n(u)/n$ and then
letting $c\to1^-$ proves the reverse inequality. Together with
\eqref{20261202eq01}, this gives
$$
 \lim_{n\to\infty}\frac{T_n(u)}n=(\log3)\eps(u).
$$

\medskip
\noindent\textbf{Step 3. The distance in $\mathrm{BMOA}$.}
We first extend the real Garnett--Jones distance theorem to
complex-valued functions. Write $u=u_1+iu_2$, where
$u_1,u_2$ are real valued. Observe that
$$
 \max_{j=1,2}\dist_{\mathrm{BMO}}(u_j,L^\infty) \le\dist_{\mathrm{BMO}}(u,L^\infty) \le\dist_{\mathrm{BMO}}(u_1,L^\infty) +\dist_{\mathrm{BMO}}(u_2,L^\infty).
$$
Moreover,
$$
 \{|u_j-(u_j)_I|>\lambda\}
 \subseteq\{|u-u_I|>\lambda\}
 \subseteq
 \bigcup_{\ell=1}^2
       \{|u_\ell-(u_\ell)_I|>\lambda/2\},
 \qquad j=1,2.
$$
By the definition of the critical exponent, it follows that
$$
 \max_{j=1,2}\eps(u_j)
 \le\eps(u)\le2\max_{j=1,2}\eps(u_j).
$$
Applying the Garnett--Jones theorem~\cite[Corollary~1.1]{GJ}
to $u_1$ and $u_2$, in its periodic form
(see~\cite[pp.~55--56]{MN}), we obtain
\begin{equation} \label{20261202eq03}
 \dist_{\mathrm{BMO}}(u,L^\infty)
 \simeq\max_{j=1,2}\eps(u_j)
 \simeq\eps(u).
\end{equation}

Finally, let $f\in\mathrm{BMOA}$. By the distance comparison
of Limani and Malman~\cite[Lemma~3.1]{LM} and \eqref{20261202eq03}, we have
\begin{align*}
 \dist_{\mathrm{BMOA}}(f,H^\infty)
\simeq\dist_{\mathrm{BMO}}(f^*,L^\infty) \simeq\eps(f^*)=\frac1{\log3}\lim_{n\to\infty}\frac{T_n(f^*)}n.
\end{align*}
This proves the second assertion.
\end{proof}

\subsection{Proof of Proposition~\ref{prop:strict}}

\begin{proof}[Proof of Proposition~\ref{prop:strict}]
The inclusion 
$$
\overline{H^\infty}^{BMOA} \subseteq \textrm{BMOA} \cap \overline{H^\infty}^{\calB}
$$
follows from the fact that $s_n(f)\le T_n(f^*)$ and Theorems~\ref{thm:main} and \ref{20261122thm02}.
To show the above inclusion is proper, we shall construct $F\in\mathrm{BMOA}$
such that
$$
 s_n(F)=o(n)
 \qquad\textrm{and}\qquad
 T_n(F^*)\ge n\log3-\log\pi
$$
for every integer $n\ge1$.

By Smith~\cite[Theorem~1.2]{Smith}
(see also~\cite{AAN}), there exists a nonconstant inner
function $\Theta$ such that
\begin{equation}\label{20261204eq01}
 \frac{(1-|z|^2)|\Theta'(z)|}{1-|\Theta(z)|^2}
 \longrightarrow0
 \qquad\text{as }|z|\to1.
\end{equation}
Without loss of generality, we may assume that $\Theta(0)=0$;
otherwise, replace $\Theta$ by its composition with the disk automorphism
$$
 w\longmapsto
 \frac{w-\Theta(0)}{1-\overline{\Theta(0)}w}.
$$

Define
$$
 F(z):=-\log(1-\Theta(z)),
 \qquad z\in\D.
$$
Since $|\Theta(z)|<1$, we have
$\operatorname{Re}(1-\Theta(z))>0$. Thus $F$ is analytic on
$\D$, and
$$
 F(0)=0
 \qquad\textrm{and}\qquad
 |\operatorname{Im}F(z)|\le\frac{\pi}{2}.
$$

\medskip
\noindent\textbf{Step 1. We prove that $F\in\mathrm{BMOA}$.}
We first verify that $F$ has an integrable boundary function.
Since $F^2$ is analytic, the mean value property gives
$$
 \int_\T F(r\zeta)^2\,dm(\zeta)=F(0)^2=0,
 \qquad 0<r<1.
$$
Hence, 
$$
\int_\T|\operatorname{Re}F(r\zeta)|^2\,dm(\zeta)= \int_\T|\operatorname{Im}F(r\zeta)|^2\,dm(\zeta).
$$
Consequently,
$$
 \int_\T|F(r\zeta)|^2\,dm(\zeta)
=2\int_\T|\operatorname{Im}F(r\zeta)|^2\,dm(\zeta) \lesssim 1.
$$
Hence $F\in H^2$. In particular, $F(r\cdot)\to F^*$ in
$L^2(\T)$ as $r\to1^-$, and
$$
 F_I=\frac1{|I|}\int_I F^*\,dm
$$
for every arc $I$.

We next estimate the mean oscillation of $F^*$.
Recall from \eqref{20261128eq03} that, for every $a\in\D$,
$$
 |k_a(\zeta)|=\frac{1-|a|^2}{|\zeta-a|^2}
 \qquad\textrm{and}\qquad
 \int_\T|k_a|\,dm=1.
$$
Since $[F-F(a)]^2\in H^1$, the Poisson formula gives
$$
 \int_\T(F^*-F(a))^2|k_a|\,dm
 =(F(a)-F(a))^2=0.
$$
Therefore, 
\begin{align} \label{20261204eq02}
 \int_\T|F^*-F(a)|^2|k_a|\,dm
 &=2\int_\T |\operatorname{Im}(F^*-F(a))|^2|k_a|\,dm \nonumber \\
 &\lesssim \int_\T|k_a|\,dm=1,
\end{align}
where we used the facts that 
$|\operatorname{Im}F^*|\le\pi/2$ almost everywhere and
$|\operatorname{Im}F(a)|\le\pi/2$.

Now fix an arc $I$, and let $z_I$ be the point defined in
Lemma~\ref{20261120lem02}. By the definition of $z_I$,
we have
$$
 1-|z_I|^2=|I|(2-|I|)
 \qquad\textrm{and}\qquad
 |\zeta-z_I|^2\lesssim |I|^2,
 \quad \zeta\in I.
$$
It follows that
$$
 |k_{z_I}(\zeta)|
 \gtrsim \frac{|I|(2-|I|)}{|I|^2}
 \gtrsim \frac1{|I|},
 \qquad \zeta\in I.
$$
Combining the above estimates with \eqref{20261204eq02}, we see that 
\begin{align*}
 \frac1{|I|}\int_I|F^*-F_I|\,dm
 &\lesssim \frac{1}{|I|}\int_I|F^*-F(z_I)|\,dm\nonumber\\
 &\lesssim \left(\frac1{|I|}\int_I|F^*-F(z_I)|^2\,dm \right)^{1/2}\nonumber\\
 &\lesssim \left(\int_\T|F^*-F(z_I)|^2|k_{z_I}|\,dm
 \right)^{1/2}
 \lesssim 1, 
\end{align*}
which gives $F\in\mathrm{BMOA}$.

\medskip
\noindent\textbf{Step 2. We prove that $s_n(F)=o(n)$.}
By Theorem~\ref{thm:main}, it suffices to show $F \in \overline{H^\infty}^{\calB}$. 
For $0<r<1$, define
$$
 h_r(z):=-\log(1-r\Theta(z))
 =\sum_{j=1}^\infty\frac{r^j\Theta(z)^j}{j}.
$$
Since $|\Theta(z)|<1$, we have
$$
 \|h_r\|_\infty
 \le\sum_{j=1}^\infty\frac{r^j}{j}
 =-\log(1-r)<\infty.
$$
Thus $h_r\in H^\infty$. Moreover,
$$
 (F-h_r)'(z)=\frac{\Theta'(z)}{1-\Theta(z)}
   -\frac{r\Theta'(z)}{1-r\Theta(z)}=\frac{(1-r)\Theta'(z)}
{(1-\Theta(z))(1-r\Theta(z))}.
$$
Using
$$
 1-|\Theta(z)|^2
 \le2(1-|\Theta(z)|)
 \le2|1-\Theta(z)|,
$$
we obtain
\begin{equation}\label{20261204eq03}
 (1-|z|^2)|(F-h_r)'(z)|
 \le  \frac{2(1-|z|^2)|\Theta'(z)|}{1-|\Theta(z)|^2} \cdot 
 \frac{1-r}{|1-r\Theta(z)|}.
\end{equation}
We have to estimate the right-hand side of \eqref{20261204eq03}. Fix $\eps>0$. By \eqref{20261204eq01}, there
exists $0<R<1$ such that
$$
 \sup_{R<|z|<1}
 \frac{(1-|z|^2)|\Theta'(z)|}{1-|\Theta(z)|^2}<\frac{\eps}{2}.
$$
Since $|1-r\Theta(z)|\ge1-r|\Theta(z)|\ge1-r$,  it follows from \eqref{20261204eq03} that
$$
 \sup_{R<|z|<1}(1-|z|^2)|(F-h_r)'(z)|
 <\eps
$$
for every $0<r<1$.

On the other hand, the Schwarz--Pick inequality gives
$$
 \frac{(1-|z|^2)|\Theta'(z)|}{1-|\Theta(z)|^2}\le1.
$$
Also, since $\Theta(0)=0$, Schwarz's lemma implies
$|\Theta(z)|\le|z|$. Hence, by
\eqref{20261204eq03},
$$
 \sup_{|z|\le R}(1-|z|^2)|(F-h_r)'(z)|
 \le\frac{2(1-r)}{1-rR}
 \le\frac{2(1-r)}{1-R}
 \longrightarrow0
 \qquad\text{as }r\to1^-.
$$
Combining the two estimates, we obtain
$$
 \limsup_{r\to1^-}\|F-h_r\|_{\calB}<\eps.
$$
Thus $F\in\overline{H^\infty}^{\,\calB}$, and Theorem~\ref{thm:main} yields $s_n(F)=o(n)$.

\medskip
\noindent\textbf{Step 3. The lower bound for $T_n(F^*)$.}
We shall apply the definition of $T_n$ with $I=\T$.
Since $F\in H^2$ and $F(0)=0$, we have
$$
 (F^*)_\T=\int_\T F^*\,dm=F(0)=0.
$$
Therefore, it suffices to construct, for each integer
$n\ge1$, a measurable set $E_n\subset\T$ such that
$$
 |E_n|=3^{-n}
 \qquad\textrm{and}\qquad
 \operatorname{Re}\bigl((F^*)_{E_n}\bigr)
 \ge n\log3-\log\pi.
$$
We begin with the following claim. 

\noindent\textbf{Claim.}
For every Borel set $A\subseteq\T$, we have
\begin{equation} \label{20261204eq04}
|\{\zeta\in\T:\Theta^*(\zeta)\in A\}|=|A|.
\end{equation}
Moreover,
$$
 F^*=-\log(1-\Theta^*)
 \qquad\text{a.e. on }\T.
$$

\textit{Proof of the claim.}
Since $\Theta$ is inner, we have $|\Theta^*|=1$ almost
everywhere. For every integer $j\ge1$, by dominated convergence
and the mean value property, we have
$$
 \int_\T(\Theta^*)^j\,dm
=\lim_{r\to1^-}\int_\T\Theta(r\zeta)^j\,dm(\zeta)
 =\Theta(0)^j=0, 
$$
which further gives
$$
 \int_\T\overline{\Theta^*}^{\,j}\,dm=0.
$$
Thus,
$$
 \int_\T\varphi(\Theta^*)\,dm
 =\int_\T\varphi\,dm
$$
for every trigonometric polynomial $\varphi$.
By uniform approximation, this identity holds for every
$\varphi\in C(\T)$. Hence, by the uniqueness of finite Borel measures on $\T$, we conclude that 
$$
 |\{\zeta\in\T:\Theta^*(\zeta)\in A\}|=|A|
$$
for every Borel set $A\subseteq\T$. This proves the first
assertion.

Taking $A=\{1\}$, we obtain
$$
 |\{\zeta\in\T:\Theta^*(\zeta)=1\}|=0.
$$
Thus, for almost every $\zeta\in\T$, the radial limit
$\Theta^*(\zeta)$ exists, has modulus $1$, and differs from
$1$. At each such point,
$\operatorname{Re}(1-\Theta^*(\zeta))>0$.
Hence, for almost every $\zeta \in \T$
$$
 F^*(\zeta)
 =\lim_{r\to1^-}\bigl[-\log(1-\Theta(r\zeta))\bigr]
 =-\log(1-\Theta^*(\zeta)).
$$
This proves the second assertion and completes the proof
of the claim.

\medskip 

For each integer $n\ge1$, define
$$
 E_n:=
 \{\zeta\in\T:
   \Theta^*(\zeta)=e^{i\theta}
   \text{ for some }|\theta|\le\pi3^{-n}\}.
$$
By \eqref{20261204eq04}, $|E_n|=3^{-n}$. 
Moreover, for almost every $\zeta\in E_n$, we have
$$
 |1-\Theta^*(\zeta)|
 =|1-e^{i\theta}|
 \le|\theta|
 \le\pi3^{-n}.
$$
It follows that
$$
 \operatorname{Re}F^*(\zeta)
 =-\log|1-\Theta^*(\zeta)|
 \ge n\log3-\log\pi
$$
for almost every $\zeta\in E_n$.
By \eqref{20261122eq12}, with $I=\T$ and $E=E_n$, we
therefore obtain
\begin{align*}
 T_n(F^*)
 &\ge |(F^*)_{E_n}-(F^*)_\T|=|(F^*)_{E_n}|\\
 &\ge\operatorname{Re}\bigl((F^*)_{E_n}\bigr)=\frac1{|E_n|}\int_{E_n}\operatorname{Re}F^*\,dm\\
 &\ge n\log3-\log\pi.
\end{align*}
Therefore, we have 
$$
 \lim_{n\to\infty}\frac{T_n(F^*)}{n} \ge \log 3, 
$$
and by Theorem~\ref{20261122thm02}, this implies
$$
 \dist_{\mathrm{BMOA}}(F,H^\infty)>0.
$$
Hence $F\notin\overline{H^\infty}^{\,\mathrm{BMOA}}$,
whereas {\bf Steps 1} and {\bf 2} show that
$F\in\mathrm{BMOA}\cap\overline{H^\infty}^{\,\calB}$.
This proves the strict inclusion.
\end{proof}

\bigskip

\section{Proof of Theorem~\ref{20261122thm01}}
\label{sec05}

Throughout this section, $F$ is a real-valued function in
$\Lambda_*(\R)$, and $\widetilde{s}_n(F)$ is defined by
\eqref{20261122eq14}. 

\subsection{Basic properties of $\widetilde{s}_n(F)$}

Recall that, for a finite interval $I=[a,b]$,
$$
 D_F(I)=\frac{F(b)-F(a)}{b-a}.
$$
If $I=\bigcup_jJ_j$ is a finite partition into intervals
with disjoint interiors, then
$$
 F(b)-F(a)=\sum_j|J_j|D_F(J_j).
$$
and hence 
\begin{equation}\label{20261204eq05}
 D_F(I)=\sum_j\frac{|J_j|}{|I|}D_F(J_j).
\end{equation}
By \eqref{20261122eq13}, the same weighted averaging identity
holds for a finite union of intervals with disjoint interiors.

Moreover, for every $x\in\R$ and $h>0$, we have
\begin{equation}\label{20261204eq06}
 D_F([x,x+h])-D_F([x-h,x])
 =\frac{F(x+h)-2F(x)+F(x-h)}h.
\end{equation}
Thus $\|F\|_*$ can be viewed as the supremum of the absolute differences
between the slopes on adjacent intervals of equal length.

\begin{lem}\label{20261204lem01}
For every $F\in\Lambda_*(\R)$, we have
\begin{equation}\label{20261204eq07}
 \frac12\|F\|_*
 \le\widetilde{s}_1(F)
 \le\|F\|_*.
\end{equation}
For all integers $n,m\ge1$, we also have
$$
 \widetilde{s}_n(F)\le\widetilde{s}_{n+1}(F)
 \qquad\textrm{and}\qquad
 \widetilde{s}_{n+m}(F)
 \le\widetilde{s}_n(F)+\widetilde{s}_m(F).
$$
Consequently,
\begin{equation}\label{eq:zygmund-limit}
 \widetilde{s}_n(F)\le n\|F\|_*
 \qquad\textrm{and}\qquad
 \lim_{n\to\infty}\frac{\widetilde{s}_n(F)}n
 =\inf_{k\ge1}\frac{\widetilde{s}_k(F)}k.
\end{equation}
\end{lem}

\begin{proof}
The proof of this lemma is similar to that of Lemma~\ref{20261124lem01}. We first prove \eqref{20261204eq07}.
Fix a finite interval $I$ and a set
$E\in\mathbf{ALG}_1(I)$. By construction, we may write
$$
 I=\bigcup_{\ell=1}^mJ_\ell
 \qquad\textrm{and}\qquad
 E=\bigcup_{\ell=1}^mK_\ell,
$$
where the $J_\ell$ partition $I$ and each $K_\ell$ is one
of the three triadic children of $J_\ell$.
Since $|K_\ell|=|J_\ell|/3$ and $|E|=|I|/3$,
by \eqref{20261204eq05}, we have
$$
 D_F(E)-D_F(I)
 =\sum_{\ell=1}^m\frac{|J_\ell|}{|I|}
       \bigl(D_F(K_\ell)-D_F(J_\ell)\bigr).
$$
Conversely, each triadic child $J^{(i)}$ belongs to
$\mathbf{ALG}_1(J)$. It follows that
$$
 \widetilde{s}_1(F)
 =\sup_J\max_{i=1,2,3}
       |D_F(J^{(i)})-D_F(J)|.
$$

Note that the three children of $J$ have equal length.
By \eqref{20261204eq06}, the slopes on consecutive
children differ by at most $\|F\|_*$. Hence
\begin{align*}
 |D_F(J^{(i)})-D_F(J)|
 &=
 \left|\frac13\sum_{\ell=1}^3
       \bigl(D_F(J^{(i)})-D_F(J^{(\ell)})\bigr)\right|\\
 &\le\frac13\sum_{\ell=1}^3
       |D_F(J^{(i)})-D_F(J^{(\ell)})|\\
 &\le\frac13\sum_{\ell=1}^3|i-\ell|\,\|F\|_*
 \le\|F\|_*.
\end{align*}
Taking the supremum over $J$ and $i$ proves the upper bound
in \eqref{20261204eq07}.

For the reverse bound, fix $x\in\R$ and $h>0$.
The intervals $[x-h,x]$ and $[x,x+h]$ are the first two
triadic children of $J=[x-h,x+2h]$. Therefore,
\begin{align*}
 \frac{|F(x+h)-2F(x)+F(x-h)|}{h}
 &=|D_F([x,x+h])-D_F([x-h,x])|\\
 &\le|D_F([x,x+h])-D_F(J)|
      +|D_F([x-h,x])-D_F(J)|\\
 &\le2\widetilde{s}_1(F).
\end{align*}
Taking the supremum over $x$ and $h$ proves the lower bound.

\medskip

We next prove the monotonicity.
Fix $E\in\mathbf{ALG}_n(I)$, and write
$$
 E=\bigcup_{J\in\mathcal I_n}J,
$$
where $\mathcal I_n$ is the family of intervals obtained
after the $n$th round of Algorithm~\ref{20261120alg01}.
For each $i=1,2,3$, set
$$
 E_i:=\bigcup_{J\in\mathcal I_n}J^{(i)}.
$$
Then $E_i\in\mathbf{ALG}_{n+1}(I)$, and
$$
 |E_i|=\frac{|E|}{3}
 \qquad\textrm{and}\qquad
 D_F(E)=\frac13\sum_{i=1}^3D_F(E_i).
$$
Consequently,
$$
 |D_F(E)-D_F(I)|
 \le\frac13\sum_{i=1}^3|D_F(E_i)-D_F(I)|
 \le\widetilde{s}_{n+1}(F).
$$
Taking the supremum over $I$ and $E$ gives
$\widetilde{s}_n(F)\le\widetilde{s}_{n+1}(F)$.

\medskip

To prove subadditivity, fix
$E\in\mathbf{ALG}_{n+m}(I)$.
Let $\mathcal I_n$ be the family selected after the first
$n$ rounds, and put
$$
 S:=\bigcup_{J\in\mathcal I_n}J.
$$
For each $J\in\mathcal I_n$, denote by $E_J$ the union of
the intervals selected from $J$ during the remaining
$m$ rounds. Then
$$
 S\in\mathbf{ALG}_n(I),
 \qquad
 E_J\in\mathbf{ALG}_m(J),
 \qquad\textrm{and}\qquad
 E=\bigcup_{J\in\mathcal I_n}E_J.
$$
Moreover,
$$
 |E_J|=3^{-m}|J|,
 \qquad
 |E|=3^{-m}|S|,
 \qquad\textrm{and}\qquad
 \frac{|E_J|}{|E|}=\frac{|J|}{|S|}.
$$
Using these identities and \eqref{20261204eq05},
we obtain
\begin{align*}
 |D_F(E)-D_F(I)|
 &=
 \left|
 D_F(S)-D_F(I)
 +\sum_{J\in\mathcal I_n}\frac{|J|}{|S|}
       \bigl(D_F(E_J)-D_F(J)\bigr)
 \right|\\
 &\le |D_F(S)-D_F(I)|
 +\sum_{J\in\mathcal I_n}\frac{|J|}{|S|}
       |D_F(E_J)-D_F(J)|\\
 &\le\widetilde{s}_n(F)+\widetilde{s}_m(F).
\end{align*}
Taking the supremum proves subadditivity.
In particular,
$$
 \widetilde{s}_n(F)
 \le n\widetilde{s}_1(F)
 \le n\|F\|_*.
$$

Finally, fix $k\ge1$. For $n>k$, write $n=qk+r$, where
$1\le r\le k$. By subadditivity,
$$
 \widetilde{s}_n(F)
 \le q\widetilde{s}_k(F)+\widetilde{s}_r(F)
 \le q\widetilde{s}_k(F)
      +\max_{1\le j\le k}\widetilde{s}_j(F).
$$
Dividing by $n$ and letting $n\to\infty$, we obtain
$$
 \limsup_{n\to\infty}\frac{\widetilde{s}_n(F)}n
 \le\frac{\widetilde{s}_k(F)}k.
$$
Since $k$ is arbitrary,
$$
 \limsup_{n\to\infty}\frac{\widetilde{s}_n(F)}n
 \le\inf_{k\ge1}\frac{\widetilde{s}_k(F)}k
 \le\liminf_{n\to\infty}\frac{\widetilde{s}_n(F)}n.
$$
This proves \eqref{eq:zygmund-limit}.
\end{proof}

\subsection{Construction of Lipschitz approximants}

We now establish a variant of Theorem~\ref{20261121thm01} for the Zygmund class.

\begin{prop}\label{prop:zygmund-approximation}
For every $F\in\Lambda_*(\R)$ and every integer $n\ge1$,
we have
\begin{equation}\label{eq:zygmund-approximation}
 \widetilde{s}_n(F)\simeq
 \inf_{G\in\operatorname{Lip}(\R)}
 \bigl(\|G\|_{\operatorname{Lip}}+n\|F-G\|_*\bigr).
\end{equation}
More precisely, there exists $G\in\operatorname{Lip}(\R)$
such that
\begin{equation}\label{20261204eq10}
\|G\|_{\operatorname{Lip}}\le\widetilde{s}_n(F)
 \qquad\textrm{and}\qquad
 \|F-G\|_*\lesssim\frac{\widetilde{s}_n(F)}n.
\end{equation}
\end{prop}

\begin{proof}
Observe that for $G\in\operatorname{Lip}(\R)$ and every finite interval
$I$, we have $|D_G(I)|\le\|G\|_{\operatorname{Lip}}$. 
By \eqref{20261122eq13}, the same bound holds for $D_G(E)$
whenever $E$ is a finite union of intervals with disjoint
interiors. Thus
$$
 \widetilde{s}_n(G)\le2\|G\|_{\operatorname{Lip}}.
$$
Using this estimate and Lemma~\ref{20261204lem01},
we obtain
\begin{equation}\label{20261204eq08}
 \begin{aligned}
 \widetilde{s}_n(F)
 &\le\widetilde{s}_n(G)+\widetilde{s}_n(F-G)\\
 &\le2\|G\|_{\operatorname{Lip}}+n\|F-G\|_*.
 \end{aligned}
\end{equation}
Taking the infimum over $G$ proves one inequality in
\eqref{eq:zygmund-approximation}.

For the reverse inequality, fix $n\ge1$. We shall construct
a real function $G\in\operatorname{Lip}(\R)$ satisfying
\eqref{20261204eq10}.
The integer $n$ remains fixed throughout the proof.

\medskip
\noindent\textbf{Step 1. Construction of the functions $G_N$.}
We first explain how to use the construction in the proof
of Lemma~\ref{20261126lem02} for interval slopes.

Fix a finite root interval $J_0$ and consider its successive
triadic subdivisions. For every interval $I$ in this grid,
put $\mathbf{ALG}_0(I)=\{I\}$ and define
$$
 \mathcal R_I:=
 \left[
 \frac1n\sum_{k=0}^{n-1}
       \sup_{E\in\mathbf{ALG}_k(I)}D_F(E)-\widetilde{s}_n(F),
 \;
 \frac1n\sum_{k=0}^{n-1}
       \inf_{E\in\mathbf{ALG}_k(I)}D_F(E)+\widetilde{s}_n(F)
 \right].
$$
This is the interval used in the proof of
Lemma~\ref{20261126lem02}, with $D_F(E)$ in place of $F_E$
and $\widetilde{s}_n(F)$ in place of $s_n(F)$.

For $0\le k\le n$, let $I_1,\ldots,I_{3^k}$ be the triadic
subintervals of $I$ of length $3^{-k}|I|$. Then
$I_\ell\in\mathbf{ALG}_k(I)$, and by \eqref{20261204eq05},
$$
 I=\bigcup_{\ell=1}^{3^k}I_\ell,
 \qquad \textrm{and} \qquad 
 D_F(I)=3^{-k}\sum_{\ell=1}^{3^k}D_F(I_\ell).
$$ 
Combining these observations with
the monotonicity in Lemma~\ref{20261204lem01}, we
obtain
$$
 D_F(I)-\widetilde{s}_n(F)
 \le\inf_{E\in\mathbf{ALG}_k(I)}D_F(E)
 \le D_F(I)
 \le\sup_{E\in\mathbf{ALG}_k(I)}D_F(E)
 \le D_F(I)+\widetilde{s}_n(F).
$$
Consequently,
$$
 D_F(I)\in\mathcal R_I
 \subseteq
 [D_F(I)-\widetilde{s}_n(F),
  D_F(I)+\widetilde{s}_n(F)].
$$

The  constructions used to prove
\eqref{20261127eq01} and \eqref{20261127eq02} apply to
intervals as well as arcs. Their averaging identities
remain valid by \eqref{20261204eq05}.
Thus, replacing $F_E$ by $D_F(E)$ in those calculations,
we obtain
$$
 \frac13\sum_{i=1}^3\inf\mathcal R_{J^{(i)}}
 \le\inf\mathcal R_J
 \qquad\textrm{and}\qquad
 \sup\mathcal R_J
 \le\frac13\sum_{i=1}^3\sup\mathcal R_{J^{(i)}}.
$$
The same telescoping argument gives
$$
 \inf\mathcal R_{J^{(i)}}-\inf\mathcal R_J
 \le\frac{\widetilde{s}_n(F)}n
 \qquad\textrm{and}\qquad
 \sup\mathcal R_{J^{(i)}}-\sup\mathcal R_J
 \ge-\frac{\widetilde{s}_n(F)}n.
$$
These are precisely the inequalities used in the inductive
selection in the proof of Lemma~\ref{20261126lem02}.
Starting with $r_{J_0}=D_F(J_0)$, that selection therefore
produces real numbers $r_J$ on the triadic descendants of
$J_0$ such that
\begin{equation}\label{eq:zygmund-grid}
 \begin{gathered}
 r_{J_0}=D_F(J_0),
 \qquad
 |r_J-D_F(J)|\le\widetilde{s}_n(F),\\
 r_J=\frac13\sum_{i=1}^3r_{J^{(i)}},
 \qquad
 |r_{J^{(i)}}-r_J|
 \le\frac{2\widetilde{s}_n(F)}n.
 \end{gathered}
\end{equation}

We now follow an argument similar to that used in the proof of
Lemma~\ref{20261125lem01}.
For $\alpha\in\R$ and $j\in\Z$, define
$$
 \mathcal D_j^\alpha
 :=
 \left\{
 [\alpha+q3^{-j},\alpha+(q+1)3^{-j}):
 q\in\Z
 \right\}.
$$
Then $\{\mathcal D_j^\alpha\}_{j\in\Z}$ is the shifted triadic
grid on $\R$ with base point $\alpha$. For each integer $N\ge1$, set
$$
 \alpha_{p,N}:=p3^{-N},
 \qquad p=0,\ldots,3^N-1.
$$
For each shift $\alpha_{p,N}$, apply the construction above
to generations $0$ through $N$ of the grid
$\{\mathcal D_j^{\alpha_{p,N}}\}_{j\in\Z}$, starting with $r_J^{\alpha_{p,N}}=D_F(J), J\in\mathcal D_0^{\alpha_{p,N}}$.
For $0\le j\le N$, define
$$
 \mathbf r_j^{\alpha_{p,N}}(x)
 :=
 \sum_{J\in\mathcal D_j^{\alpha_{p,N}}}
 r_J^{\alpha_{p,N}}\mathbf1_J(x),
 \qquad x\in\R.
$$
Since each $\alpha_{p,N}$ is an integer multiple of $3^{-N}$,
we have
$$
 \mathcal D_N^{\alpha_{p,N}}
 =\mathcal D_N^0
 =\{[q3^{-N},(q+1)3^{-N}):q\in\Z\}.
$$

Let $F_N$ be the piecewise linear interpolation of $F$ on
$3^{-N}\Z$, that is,
$$
 F_N(x):=
 F(q3^{-N})
 +\frac{x-q3^{-N}}{3^{-N}}
 \bigl(F((q+1)3^{-N})-F(q3^{-N})\bigr),
 \qquad q3^{-N}\le x\le(q+1)3^{-N},
$$
for every $q\in\Z$, and also define
$$
 \mathbf v_N
 :=\sum_{J\in\mathcal D_N^0}D_F(J)\mathbf1_J,
 \qquad
 \mathbf u_N
 :=3^{-N}\sum_{p=0}^{3^N-1}
 \bigl(\mathbf v_N-\mathbf r_N^{\alpha_{p,N}}\bigr).
$$
Then $F_N$ is locally absolutely continuous and
$F_N'=\mathbf v_N$ almost everywhere.
By \eqref{eq:zygmund-grid},
$$
 \|\mathbf v_N-\mathbf r_N^{\alpha_{p,N}}\|_\infty
 =
 \sup_{J\in\mathcal D_N^0}
 |D_F(J)-r_J^{\alpha_{p,N}}|
 \le\widetilde{s}_n(F).
$$
Consequently,
\begin{equation}\label{eq:zygmund-un}
 \|\mathbf u_N\|_\infty
 \le
 3^{-N}\sum_{p=0}^{3^N-1}
 \|\mathbf v_N-\mathbf r_N^{\alpha_{p,N}}\|_\infty
 \le\widetilde{s}_n(F).
\end{equation}
Setting
$$
 G_N(x):=\int_0^x\mathbf u_N(y)\,dy,
$$
we obtain
$$
 G_N(0)=0,
 \qquad \textrm{and} \qquad \|G_N\|_{\operatorname{Lip}}\le\widetilde{s}_n(F).
$$

\medskip
\noindent\textbf{Step 2. An estimate for $F_N-G_N$.}
We shall prove the following estimate for $3^{-N}\le s<1/2$.

\medskip
\noindent\textbf{Claim.}
For every $x\in\R$ and $3^{-N}\le s<1/2$, we have
\begin{equation}\label{20261205eq10}
 \frac{|(F_N-G_N)(x+s)-2(F_N-G_N)(x)
                    +(F_N-G_N)(x-s)|}{s}
 \lesssim
 \frac{\widetilde{s}_n(F)}n+\|F\|_*s.
\end{equation}
Here, the implicit constant is independent of $F,n,N,x$, and $s$.

\medskip
\noindent\textit{Proof of the claim.}
Set $I_-=[x-s,x]$ and $I_+=[x,x+s]$.
For a locally integrable function $v$, write
$v_I=|I|^{-1}\int_Iv(y)\,dy$.
Since
$$
 (F_N-G_N)'=\mathbf v_N-\mathbf u_N
 =3^{-N}\sum_{p=0}^{3^N-1}\mathbf r_N^{\alpha_{p,N}}
 \qquad\text{a.e. on }\R,
$$
we have
\begin{equation}\label{20261204eq11}
 \begin{aligned}
 \frac{(F_N-G_N)(x+s)-2(F_N-G_N)(x)+(F_N-G_N)(x-s)}s=3^{-N}\sum_{p=0}^{3^N-1}
 \left((\mathbf r_N^{\alpha_{p,N}})_{I_+}
       -(\mathbf r_N^{\alpha_{p,N}})_{I_-}\right).
 \end{aligned}
\end{equation}
For $0\le j<N$, put
$$
 \mathbf d_j^{\alpha_{p,N}}
 :=\mathbf r_{j+1}^{\alpha_{p,N}}-\mathbf r_j^{\alpha_{p,N}}.
$$
Since
\begin{equation}\label{20261204eq12}
 \mathbf r_N^{\alpha_{p,N}}
 =\mathbf r_0^{\alpha_{p,N}}+\sum_{j=0}^{N-1}\mathbf d_j^{\alpha_{p,N}},
\end{equation}
taking absolute values in \eqref{20261204eq11} gives
$$
 \bigl|\text{LHS of \eqref{20261204eq11}}\bigr|
 \le\mathcal K_1+\mathcal K_2,
$$
where
$$
 \mathcal K_1:=3^{-N}\sum_{p=0}^{3^N-1}
 \left|(\mathbf r_0^{\alpha_{p,N}})_{I_+}
 -(\mathbf r_0^{\alpha_{p,N}})_{I_-}\right|,
$$
and
$$
\mathcal K_2:=\sum_{j=0}^{N-1}3^{-N}\sum_{p=0}^{3^N-1}
 \left|(\mathbf d_j^{\alpha_{p,N}})_{I_+}
-(\mathbf d_j^{\alpha_{p,N}})_{I_-}\right|.
$$

\medskip
\noindent\textit{Estimate of $\mathcal K_1$.}
The function $\mathbf r_0^{\alpha_{p,N}}$ equals $D_F(J)$
on each $J\in\mathcal D_0^{\alpha_{p,N}}$.
By \eqref{20261204eq06}, its values on adjacent unit intervals
differ by at most $\|F\|_*$.
Since $2s<1$, the interval $[x-s,x+s]$ contains at most one
point of $\alpha_{p,N}+\Z$. Hence
$$
 \left|(\mathbf r_0^{\alpha_{p,N}})_{I_+}
       -(\mathbf r_0^{\alpha_{p,N}})_{I_-}\right|
 \le\|F\|_* \cdot \#\bigl([x-s,x+s]\cap(\alpha_{p,N}+\Z)\bigr).
$$
Therefore, since 
$$
 \bigsqcup_{p=0}^{3^N-1}(\alpha_{p,N}+\Z)=3^{-N}\Z,
$$
we obtain
\begin{equation}\label{20261204eq13}
 \mathcal K_1
\le3^{-N} \cdot \|F\|_*\#\bigl([x-s,x+s]\cap3^{-N}\Z\bigr) \le 3^{-N} \cdot (2s3^N+1) \cdot \|F\|_*
 \le3s\|F\|_*,
\end{equation}
where the last inequality follows from $s\ge3^{-N}$.

\medskip
\noindent\textit{Estimate of $\mathcal K_2$.}
Fix $0\le j<N$.
For each $p$ and every $J\in\mathcal D_j^{\alpha_{p,N}}$,
\eqref{eq:zygmund-grid} gives
\begin{equation}\label{20261204eq15}
 \|\mathbf d_j^{\alpha_{p,N}}\|_\infty
 \le\frac{2\widetilde{s}_n(F)}n,
 \qquad
 \int_J\mathbf d_j^{\alpha_{p,N}}(y)\,dy=0.
\end{equation}
Indeed, the second identity follows from
$$
 \int_J\mathbf d_j^{\alpha_{p,N}}(y)\,dy
 =|J| \cdot \left(\frac13\sum_{i=1}^3r_{J^{(i)}}^{\alpha_{p,N}}-r_J^{\alpha_{p,N}}\right)=0.
$$
We consider two cases.

\medskip
\noindent $\bullet$ \textit{Case I: $3^{-j}\le s$.}
By \eqref{20261204eq15}, the integral of
$\mathbf d_j^{\alpha_{p,N}}$ over every complete interval
of $\mathcal D_j^{\alpha_{p,N}}$ contained in $I_\pm$ is zero.
The remaining pieces have total length at most $2\cdot3^{-j}$.
Thus
$$
 \left|\int_{I_\pm}\mathbf d_j^{\alpha_{p,N}}(y)\,dy\right|
 \lesssim\frac{\widetilde{s}_n(F)}n \cdot 3^{-j}, 
$$
which further gives
\begin{equation}\label{20261204eq17}
 3^{-N}\sum_{p=0}^{3^N-1}
 \left|(\mathbf d_j^{\alpha_{p,N}})_{I_+}
       -(\mathbf d_j^{\alpha_{p,N}})_{I_-}\right|
 \lesssim \frac{\widetilde{s}_n(F)}n \cdot \frac{3^{-j}}s.
\end{equation}

\medskip

\noindent $\bullet$ \textit{Case II: $3^{-j}>s$.}
For each $p=0,\ldots,3^N-1$, we consider the following two subcases.

\smallskip
\noindent\textsf{Case II.1.}
The interval $[x-s,x+s]$ contains no endpoint of an interval
in $\mathcal D_{j+1}^{\alpha_{p,N}}$.
Then $[x-s,x+s]\subset J$ for some
$J\in\mathcal D_{j+1}^{\alpha_{p,N}}$.
Since $\mathbf d_j^{\alpha_{p,N}}$ is constant on $J$, we have
$$
 (\mathbf d_j^{\alpha_{p,N}})_{I_+}
 =(\mathbf d_j^{\alpha_{p,N}})_{I_-}.
$$

\smallskip
\noindent\textsf{Case II.2.}
The interval $[x-s,x+s]$ contains at least one endpoint of
an interval in $\mathcal D_{j+1}^{\alpha_{p,N}}$.
In this case, \eqref{20261204eq15} gives
$$
 \left|(\mathbf d_j^{\alpha_{p,N}})_{I_+}
       -(\mathbf d_j^{\alpha_{p,N}})_{I_-}\right|
 \lesssim \|\mathbf d_j^{\alpha_{p,N}}\|_\infty
 \lesssim \frac{\widetilde{s}_n(F)}n.
$$

We next estimate the number of indices $p$ for which
$[x-s,x+s]$ contains such an endpoint.
For each $q\in\Z$ with $q3^{-N}\in[x-s,x+s]$, we have
$$
 q3^{-N}\in\alpha_{p,N}+3^{-j-1}\Z
 \quad\Longleftrightarrow\quad
 p\equiv q\pmod{3^{N-j-1}}.
$$
Note that exactly $3^{j+1}$ indices $0\le p<3^N$ satisfy this congruence.
Consequently,
\begin{align*}
 &3^{-N}\#\left\{0\le p<3^N:
 [x-s,x+s]\cap(\alpha_{p,N}+3^{-j-1}\Z)\ne\varnothing\right\} \\
 &\quad \le3^{-N} \cdot 3^{j+1} \cdot 
 \#\bigl([x-s,x+s]\cap3^{-N}\Z\bigr)\\
 &\quad \le3^{-N} \cdot 3^{j+1}\cdot (2s3^N+1)
 \lesssim s3^j,
\end{align*}
where the last inequality follows from $s\ge3^{-N}$.

As a consequence, 
\begin{equation}\label{20261204eq16}
 3^{-N}\sum_{p=0}^{3^N-1}
 \left|(\mathbf d_j^{\alpha_{p,N}})_{I_+}
       -(\mathbf d_j^{\alpha_{p,N}})_{I_-}\right|
 \lesssim \frac{\widetilde{s}_n(F)}n \cdot s3^j.
\end{equation}

Combining \eqref{20261204eq17} and
\eqref{20261204eq16}, we obtain
\begin{align*}
 \mathcal K_2
 \lesssim\frac{\widetilde{s}_n(F)}n
 \left(
 \sum_{\substack{0\le j<N\\3^{-j}\le s}}\frac{3^{-j}}s
 +\sum_{\substack{0\le j<N\\3^{-j}>s}}s3^j
 \right) \lesssim\frac{\widetilde{s}_n(F)}n.
\end{align*}
Together with \eqref{20261204eq13}, this yields
$$
 \bigl|\text{LHS of \eqref{20261204eq11}}\bigr|
 \le\mathcal K_1+\mathcal K_2
 \lesssim\|F\|_*s+\frac{\widetilde{s}_n(F)}n.
$$
This proves the claim.

\medskip
\noindent\textbf{Step 3. Passage to the limit.}
By \eqref{eq:zygmund-un}, we have $G_N(0)=0$ and
$\|G_N\|_{\operatorname{Lip}}\le\widetilde{s}_n(F)$.
By the Arzel\`a--Ascoli theorem and a standard diagonalization argument,
we may pass to a subsequence, still denoted by $G_N$, such that
$$
 G_N\longrightarrow\mathcal G_0
 \qquad\text{locally uniformly on }\R,
$$
where
$$
 \mathcal G_0(0)=0,
 \qquad
 \|\mathcal G_0\|_{\operatorname{Lip}}\le\widetilde{s}_n(F).
$$
Since $F$ is uniformly continuous on every compact interval,
it follows from the definition of $F_N$ that
$$
 F_N\longrightarrow F
 \qquad\text{locally uniformly on }\R.
$$
Fix $x\in\R$ and $0<s<1/2$.
For all sufficiently large $N$, we have $3^{-N}\le s$.
Passing to the limit in \eqref{20261205eq10},
we obtain
\begin{equation}\label{20261205eq01}
 \frac{|(F-\mathcal G_0)(x+s)-2(F-\mathcal G_0)(x)+(F-\mathcal G_0)(x-s)|}{s}\lesssim\frac{\widetilde{s}_n(F)}n+\|F\|_*s.
\end{equation}

\medskip
\noindent\textbf{Step 4. The estimate for arbitrary $s>0$.}
Finally, we extend \eqref{20261205eq01} to all $s>0$.
To this end, fix an arbitrary integer $R\ge1$.
We apply \textbf{Step~3} to the function $x\mapsto R^{-1}F(Rx)$
to obtain an estimate for $0<s<R/2$.

For every finite union of intervals $E$ of positive length,
we have $D_{R^{-1}F(R\cdot)}(E)=D_F(RE)$.
Since $E\in\mathbf{ALG}_n(I)$ if and only if
$RE\in\mathbf{ALG}_n(RI)$, we obtain
$\widetilde{s}_n\bigl(R^{-1}F(R\cdot)\bigr)=\widetilde{s}_n(F)$.
Moreover, by the definition of the Zygmund seminorm,
we have $\bigl\|R^{-1}F(R\cdot)\bigr\|_*=\|F\|_*$.

Applying \textbf{Step~3} to $R^{-1}F(R\cdot)$,
we obtain a function $\mathcal H_R$ with $\mathcal H_R(0)=0$
and $\|\mathcal H_R\|_{\operatorname{Lip}}\le\widetilde{s}_n\bigl(R^{-1}F(R\cdot)\bigr)=\widetilde{s}_n(F)$.
Set
$$
 \mathcal G_R(x):=R\mathcal H_R(x/R).
$$
Then
$$
 \mathcal G_R(0)=0,
 \qquad \textrm{and} \qquad 
 \|\mathcal G_R\|_{\operatorname{Lip}}
 =\|\mathcal H_R\|_{\operatorname{Lip}}
 \le\widetilde{s}_n(F).
$$
For $x\in\R$ and $0<s<R/2$, applying \eqref{20261205eq01} at $x/R$ with increment $s/R$, we have 
$$
 \frac{|(F-\mathcal G_R)(x+s)-2(F-\mathcal G_R)(x) +(F-\mathcal G_R)(x-s)|}{s}
\lesssim\frac{\widetilde{s}_n(F)}n+\|F\|_*\frac{s}{R}.
$$
Note that the implicit constant above is independent of $R$.

Since $\mathcal G_R(0)=0$ and
$\|\mathcal G_R\|_{\operatorname{Lip}}\le\widetilde{s}_n(F)$,
another application of the Arzel\`a--Ascoli theorem yields a subsequence
converging locally uniformly on $\R$ to a function $\mathcal G$ with
$$
 \|\mathcal G\|_{\operatorname{Lip}}\le\widetilde{s}_n(F).
$$
Fix $x\in\R$ and $s>0$.
For all sufficiently large $R$, we have $2s<R$.
Letting $R\to\infty$ along the chosen subsequence, we deduce that 
$$
 \frac{|(F-\mathcal G)(x+s)-2(F-\mathcal G)(x)+(F-\mathcal G)(x-s)|}{s}
 \lesssim\frac{\widetilde{s}_n(F)}n. 
$$
Taking the supremum over $x\in\R$ and $s>0$, we conclude that
$$
 \|F-\mathcal G\|_*\lesssim\frac{\widetilde{s}_n(F)}n.
$$
This establishes \eqref{20261204eq10} and gives the reverse
inequality in \eqref{eq:zygmund-approximation}.
\end{proof}

\subsection{Completion of the proof}

\begin{proof}[Proof of Theorem~\ref{20261122thm01}]
By Lemma~\ref{20261204lem01},
$$
\lim_{n\to\infty}\frac{\widetilde{s}_n(F)}n
 =\inf_{k\ge1}\frac{\widetilde{s}_k(F)}k.
$$
For each $G\in\operatorname{Lip}(\R)$, \eqref{20261204eq08}
gives
$$
 \frac{\widetilde{s}_n(F)}n
 \le
 \frac{2\|G\|_{\operatorname{Lip}}}{n}
 +\|F-G\|_*.
$$
Letting $n\to\infty$ and then taking the infimum over $G$,
we obtain
$$
\lim_{n\to\infty}\frac{\widetilde{s}_n(F)}n
\le\dist_{\Lambda_*}\bigl(F,\operatorname{Lip}(\R)\bigr).
$$
Conversely, by \eqref{20261204eq10},
$$
\dist_{\Lambda_*}\bigl(F,\operatorname{Lip}(\R)\bigr)
 \lesssim
 \frac{\widetilde{s}_n(F)}n
 \qquad(n\ge1).
$$
Taking the infimum over $n$ gives
$$
\dist_{\Lambda_*}\bigl(F,\operatorname{Lip}(\R)\bigr)
 \lesssim
 \inf_{n\ge1}\frac{\widetilde{s}_n(F)}n
=\lim_{n\to\infty}\frac{\widetilde{s}_n(F)}n.
$$
This proves \eqref{eq:zygmund-distance}. In particular,
$$
 F\in\overline{\operatorname{Lip}(\R)}^{\,\Lambda_*}
 \quad\Longleftrightarrow\quad \lim_{n\to\infty}\frac{\widetilde{s}_n(F)}n=0.
$$
\end{proof}

\bigskip 

\section{An explicit computation of the Bloch distance}\label{sec06}

Finally, we give an example for which both the growth of $s_n$ and the distance to $H^\infty$ can be computed explicitly.

\begin{exa}\label{exa:logarithm}
Let $g(z)=-\log(1-z)$. We have
\begin{equation}  \label{20261121eq03}
 s_n(g)=n\log3+O(1),
 \qquad \textrm{and} \qquad 
 \dist_{\calB}(g,H^\infty)=2,
\end{equation} 
where the error term is bounded independently of $n$.
First, $g\in\calB$ and $\|g\|_{\calB}=2$, since
$$
 (1-|z|^2)|g'(z)|=\frac{1-|z|^2}{|1-z|}
 \le1+|z|<2,
$$
and
$$
 (1-r^2)g'(r)=1+r\to 2 \qquad \textrm{as} \quad r \to 1^{-}. 
$$

For measurable $E\subseteq\T$ of positive measure, recall that
$$
 g_E=\frac1{|E|}\int_Eg^*\,dm.
$$
Note that the above average is well-defined, since
$$
 |g(r\zeta)|\lesssim1+\log\frac2{|1-\zeta|},
 \qquad 0<r<1,\quad\zeta\in\T\setminus\{1\},
$$
and the function on the right is integrable on $\T$.
We now prove the two assertions in \eqref{20261121eq03}. 

\vspace{0.1cm}

\noindent $\bullet$ {\bf The growth of $s_n(g)$.}
For $0<a\le1/6$, let $I_a=\{e^{2\pi it}:0<t<a\}$. Then
\begin{equation} \label{20261121eq04} 
 g_{I_a}
 =\lim_{r\to1^-}\frac1a\int_0^a g(re^{2\pi it})\,dt
 =\frac1a\int_0^a g^*(e^{2\pi it})\,dt.
\end{equation} 
Therefore, using $|1-e^{2\pi it}|=2\pi t(1+O(t^2))$, we obtain
\begin{equation}\label{eq:log-small-arc}
 \operatorname{Re}g_{I_a}
 =\frac1a\int_0^a\log\frac1{|1-e^{2\pi it}|}\,dt
 =\log\frac1a+1-\log(2\pi)+O(a^2).
\end{equation}
Next, we apply Algorithm~\ref{20261120alg01} to $I_a$ and choose
$E$ as follows. At the $k$th round, $1\le k\le n$, we leave
$J=I_{3^{-(k-1)}a}$ undivided in Step~1 and select its first
triadic child
$$
 I_{3^{-k}a}=\{e^{2\pi it}:0<t<3^{-k}a\}
$$
in Step~2. After $n$ rounds, we obtain
$E=I_{3^{-n}a}\in\mathbf{ALG}_n(I_a)$. The corresponding mean is
$$
 g_{I_{3^{-n}a}}
 =\frac1{3^{-n}a}\int_0^{3^{-n}a}g^*(e^{2\pi it})\,dt.
$$
Thus, by \eqref{eq:log-small-arc}, we obtain
$$
 s_n(g)\ge
 \operatorname{Re}\bigl(g_{I_{3^{-n}a}}-g_{I_a}\bigr)
 =n\log3+O(a^2).
$$
For each fixed $n$, letting $a\to0^+$ in this estimate, we deduce
that $s_n(g)\ge n\log3$, which proves the desired lower bound.
\vspace{0.1cm}

To prove the upper bound, it suffices to show that
$$
 |g_E-g_I|\le\log\frac{|I|}{|E|}+O(1)
$$
for every arc $I$ and every measurable set $E\subseteq I$ with
$|E|>0$. The desired upper bound then follows from the fact that $|E|=3^{-n}|I|$. Since $|\operatorname{Im}g^*(\zeta)|\le\pi/2$, we have
$$
 |g_E-g_I|
 \le|\operatorname{Re}(g_E-g_I)|
    +|\operatorname{Im}(g_E-g_I)|
 \le|\operatorname{Re}(g_E-g_I)|+\pi.
$$
Thus it remains to prove the following claim.

\begin{namedthm*}{Claim}
For every arc $I$ and every measurable set $E\subseteq I$ of
positive measure, we have
$$
 |\operatorname{Re}(g_E-g_I)|
 \le\log\frac{|I|}{|E|}+O(1),
$$
where the error is bounded by an absolute constant.
\end{namedthm*}

\begin{proof}[Proof of the claim]
Write $d(\zeta,1)$ for the normalized arclength distance from
$\zeta$ to $1$. Since $|1-\zeta|\simeq d(\zeta,1)$, we have
$$
 \operatorname{Re}g^*(\zeta)
 =\log\frac1{d(\zeta,1)}+O(1).
$$
We consider two cases.

\vspace{0.1cm}

\noindent {\it \underline{Case I.}} Suppose that $\inf_{\zeta\in I}d(\zeta,1)\ge|I|$.
Then
$$
 \sup_{\zeta\in I}d(\zeta,1)
 \le\inf_{\zeta\in I}d(\zeta,1)+|I|
 \le2\inf_{\zeta\in I}d(\zeta,1).
$$
Consequently,
$$
 |\operatorname{Re}(g_E-g_I)|
 \le\sup_{\zeta,\eta\in I}
       |\operatorname{Re}g^*(\zeta)
        -\operatorname{Re}g^*(\eta)|
 \lesssim1,
$$
which proves the claim in this case.

\noindent {\it \underline{Case II.}} Suppose that $\inf_{\zeta\in I}d(\zeta,1)<|I|$.
Then $d(\zeta,1)\le2|I|$ on $I$, and hence
\begin{equation}\label{eq:log-pointwise-lower}
 \operatorname{Re}g^*(\zeta)
 \ge\log\frac1{|I|}-O(1),
 \qquad \zeta\in I.
\end{equation}
Note also that for every measurable set $A\subseteq\T$ of positive measure, one has
\begin{equation}\label{20261121eq10}
 \begin{aligned}
 \frac1{|A|}\int_A\log\frac1{d(\zeta,1)}\,dm(\zeta)
 &=\frac1{|A|}\int_0^\infty
      |\{\zeta\in A:d(\zeta,1)<e^{-t}\}|\,dt\\
 &\le\int_0^\infty
       \min\left\{1,\frac{2e^{-t}}{|A|}\right\}\,dt\\
 &=\int_0^{\log(2/|A|)}1\,dt
   +\frac2{|A|}\int_{\log(2/|A|)}^\infty e^{-t}\,dt\\
 &=\log\frac2{|A|}+1.
 \end{aligned}
\end{equation}
By \eqref{eq:log-pointwise-lower} and
\eqref{20261121eq10} with $A=E$, we obtain
\begin{equation}\label{eq:log-difference-upper}
 \begin{aligned}
 \operatorname{Re}(g_E-g_I)
 &\le\frac1{|E|}\int_E\log\frac1{d(\zeta,1)}\,dm(\zeta)
       -\log\frac1{|I|}+O(1)\\
 &\le\log\frac2{|E|}+1-\log\frac1{|I|}+O(1)\\
 &=\log\frac{|I|}{|E|}+O(1).
 \end{aligned}
\end{equation}
Similarly, using \eqref{eq:log-pointwise-lower} on $E$ and
applying \eqref{20261121eq10} with $A=I$, we have
$$
 \begin{aligned}
 \operatorname{Re}(g_I-g_E)
 &\le\frac1{|I|}\int_I\log\frac1{d(\zeta,1)}\,dm(\zeta)
       -\log\frac1{|I|}+O(1)\\
 &\le\log\frac2{|I|}+1-\log\frac1{|I|}+O(1)\\
 &=O(1).
 \end{aligned}
$$
Combining this estimate with \eqref{eq:log-difference-upper},
we conclude that
$$
 |\operatorname{Re}(g_E-g_I)|
 \le\log\frac{|I|}{|E|}+O(1),
$$
as required.
\end{proof}

The proof of the first assertion in \eqref{20261121eq03} is complete. 

\medskip 

\noindent {\bf The Bloch distance of $g$.}
Since $0\in H^\infty$, we have
$\dist_{\calB}(g,H^\infty)\le\|g\|_{\calB}=2$.
To prove the reverse inequality, we argue by contradiction.
Suppose that there exists $h\in H^\infty$ such that
$M:=\|g-h\|_{\calB}<2$. By the definition of the Bloch seminorm,
we have
$$
 |g'(r)-h'(r)|\le\frac{M}{1-r^2},
 \qquad 0\le r<1.
$$
Set $r_0=M/2$. For $r_0\le r<1$, since $g'(r)=1/(1-r)$ is real, we therefore obtain
\begin{equation}\label{eq:log-derivative-lower}
 \begin{aligned}
 \operatorname{Re}h'(r)
 &=\frac1{1-r}
   -\operatorname{Re}\bigl(g'(r)-h'(r)\bigr)\\
 &\ge\frac1{1-r}-|g'(r)-h'(r)|\\
 &\ge\frac1{1-r}-\frac{M}{1-r^2}\\
 &=\frac{1+r-M}{(1+r)(1-r)}
 \ge\frac{2-M}{4(1-r)}.
 \end{aligned}
\end{equation}
Here the last inequality follows from
$1+r-M\ge1-M/2=(2-M)/2$ and $1+r\le2$.
Integrating \eqref{eq:log-derivative-lower} from $r_0$ to $r$,
we obtain
$$
 \begin{aligned}
 \operatorname{Re}h(r)-\operatorname{Re}h(r_0)
 &=\int_{r_0}^r\operatorname{Re}h'(t)\,dt\\
 &\ge\frac{2-M}{4}\int_{r_0}^r\frac{dt}{1-t}\\
 &=\frac{2-M}{4}\log\frac{1-r_0}{1-r}
 \longrightarrow+\infty
 \qquad\text{as }r\to1^-.
 \end{aligned}
$$
This contradicts the boundedness of $h$. Therefore,
$\|g-h\|_{\calB}\ge2$ for every $h\in H^\infty$, and hence $\dist_{\calB}(g,H^\infty)=2$.
\end{exa} 

\medskip 

\noindent{\bf Statement on use of AI.} The mathematical ideas, arguments, and proofs in this article are the authors' own work. Generative AI tools were used solely for language polishing and proofreading during manuscript preparation. The authors independently verified all mathematical content and take full responsibility for its correctness.
\vspace{0.2cm}

\noindent{\bf Acknowledgement.}
The first author was supported by the NSF grant DMS-2555999 and by the Simons Travel grant MPS-TSM-00007213.

\end{document}